\documentclass[12pt]{amsart}  	% use "amsart" instead of "article" for AMSLaTeX format

\usepackage[margin=1in]{geometry}  % set the margins to 1in on all sides

\usepackage[all]{xy}						% TeX will automatically convert eps --> pdf in pdflatex		
\usepackage{amssymb}
\usepackage{amscd,latexsym,amsthm,amsfonts,amssymb,amsmath,amsxtra}
\usepackage[colorlinks]{hyperref}
\usepackage{mathtools}
\usepackage{tabularx}
\usepackage{tikz-cd}
\usepackage{tensor}
\usepackage{newpxtext}
\usepackage{newpxmath}

\usepackage{chngcntr}
\numberwithin{equation}{section}
\newcounter{keepeqno}

\hypersetup{linkcolor=black, citecolor=black}

\newcommand{\BA}{{\mathbb {A}}}

\newcommand{\BC}{{\mathbb {C}}}

\newcommand{\BF}{{\mathbb {F}}}
\newcommand{\BG}{{\mathbb {G}}}
\newcommand{\BH}{{\mathbb {H}}}

\newcommand{\BL}{{\mathbb {L}}}

\newcommand{\BT}{{\mathbb {T}}}

\newcommand{\BX}{{\mathbb {X}}}

\newcommand{\CA}{{\mathcal {A}}}

\newcommand{\CC}{{\mathcal {C}}}

\newcommand{\CH}{{\mathcal {H}}}

\newcommand{\CN}{{\mathcal {N}}}
\newcommand{\CO}{{\mathcal {O}}}

\newcommand{\CS}{{\mathcal {S}}}
\newcommand{\CT}{{\mathcal {T}}}
\newcommand{\CU}{{\mathcal {U}}}
\newcommand{\CV}{{\mathcal {V}}}

\newcommand{\FS}{{\mathfrak {S}}}

\newcommand{\Fh}{{\mathfrak {h}}}

\newcommand{\Fl}{{\mathfrak {l}}}

\newcommand{\Fo}{{\mathfrak {o}}}
\newcommand{\Fp}{{\mathfrak {p}}}
\newcommand{\Fq}{{\mathfrak {q}}}

\newcommand{\Fs}{{\mathfrak {s}}}

\newcommand{\RB}{{\mathrm {B}}}
\newcommand{\RC}{{\mathrm {C}}}
\newcommand{\RD}{{\mathrm {D}}}
\newcommand{\RE}{{\mathrm {E}}}
\newcommand{\RF}{{\mathrm {F}}}
\newcommand{\RG}{{\mathrm {G}}}
\newcommand{\RH}{{\mathrm {H}}}
\newcommand{\RI}{{\mathrm {I}}}
\newcommand{\RJ}{{\mathrm {J}}}

\newcommand{\RL}{{\mathrm {L}}}
\newcommand{\RM}{{\mathrm {M}}}
\newcommand{\RN}{{\mathrm {N}}}

\newcommand{\RP}{{\mathrm {P}}}

\newcommand{\RT}{{\mathrm {T}}}
\newcommand{\RU}{{\mathrm {U}}}
\newcommand{\RV}{{\mathrm {V}}}

\newcommand{\RX}{{\mathrm {X}}}

\newcommand{\disc}{{\mathrm{disc}}}

\newcommand{\End}{{\mathrm{End}}}

\newcommand{\Gal}{{\mathrm{Gal}}}

\newcommand{\GL}{{\mathrm{GL}}}

\newcommand{\Mat}{{\mathrm{Mat}}}

\newcommand{\PGL}{{\mathrm{PGL}}}

\newcommand{\Res}{{\mathrm{Res}}}

\newcommand{\SL}{{\mathrm{SL}}}

\newcommand{\Sp}{{\mathrm{Sp}}}

\newcommand{\hht}{{\mathrm{ht}}}
\newcommand{\tr}{{\mathrm{tr}}}

\newcommand{\ud}{\,\mathrm{d}}
\newcommand{\vol}{{\mathrm{vol}}}

\def\diag{{\rm diag}}

\def\Pf{{\mathrm{Pf}}}

\def\rss{\mathrm{rss}}

\newcommand{\sslash}{\mathbin{/\mkern-6mu/}}

\newtheorem{thm}{Theorem}[section]
\newtheorem{dfn}[thm]{Definition}
\newtheorem{rmk}[thm]{Remark}

\newtheorem{prp}[thm]{Proposition}
\newtheorem{lem}[thm]{Lemma}
\newtheorem{cor}[thm]{Corollary}

\makeatletter

\newcommand{\Rmnum}[1]{\expandafter\@slowromancap\romannumeral #1@}
\makeatother

\begin{document}

    \title[Relative Trace Formulas for Symplectic Periods]{Relative Trace Formulas for Symplectic Periods}

    \author{Zhaolin Li}
    
    \address{Department of Mathematics, Johns Hopkins University, 404 Krieger Hall, 3400 N. Charles Street, Baltimore, Maryland, 21218\\ USA.
}
    \email{zli468@jh.edu}

     \author{Dongwen Liu}
    
    \address{School of Mathematical Sciences, Zhejiang University, 866 Yuhangtang Rd, Hangzhou, Zhejiang, 310058\\P. R. China
}
    \email{maliu@zju.edu.cn}
    \date{\today}

\begin{abstract}
In this paper, we propose a comparison of relative trace formulas to study the symplectic periods of the quasi-split unitary group. We establish smooth transfer, the fundamental lemma for the full spherical Hecke algebra, and the full geometric comparison.

\end{abstract}

   \maketitle
 \tableofcontents

\section{Introduction}

\subsection{Symplectic Periods of Unitary Groups}

Let $\RF$ be a global field, $\BG$ a reductive group over $\RF$, and $\BH\subset\BG$ an algebraic subgroup. For an automorphic form $\varphi$ on $\BG(\BA_{\RF})$, where $\BA_{\RF}$ is the ring of ad\`eles of $\RF$, its $\BH$-period is the integral
\[
\int_{[\BH]}\varphi(h)\ud h,\;\mathrm{where}\;[\BH]:=\BH(\RF)\backslash\BH(\BA_{\RF}),
\]
whenever it converges. An automorphic form is called $\BH$-distinguished if this period is nonzero. 

Periods of automorphic forms are usually related to $L$-values. In his celebrated work \cite{Wal85},  J.-L. Waldspurger related toric periods of $\PGL_2$ associated with a quadratic field extension $\RE/\RF$ to the central $L$-value of the base change of the automorphic representation to $\RE$. J.-L. Waldspurger's result on toric periods has inspired several generalizations, including the unitary Gan-Gross-Prasad conjecture, which has been studied in a series of papers \cite{JR11, Yun11, Zha14, BP21, BPLZZ21, BPCZ22, BPC25}. 

Y. Sakellaridis and A. Venkatesh~\cite{SV17} proposed a general framework relating global $\BH$-periods on automorphic representations of $\BG$ to the dual group $\BG_{\BX}^{\vee}$ attached to the spherical variety $\BX:=\BH\backslash\BG$. D. Ben-Zvi, Y. Sakellaridis, and A. Venkatesh~\cite{BZSV24} subsequently placed this relationship in the broader setting of relative Langlands duality, which pairs certain Hamiltonian $\BG$-spaces with Hamiltonian spaces for the Langlands dual group $\BG^{\vee}$. In this framework, the space on the $\BG$-side defines an automorphic period, while its dual predicts the $L$-values that occur in the corresponding period formula. For certain strongly tempered spherical varieties, Z. Mao, C. Wan, and L. Zhang~\cite{MWZ26} made this prediction explicit by identifying the $L$-functions whose central values are expected to occur.

Let us turn to symplectic periods, the focus of this paper. In \cite{JR92}, H. Jacquet and S. Rallis proved that symplectic periods vanish identically on the cuspidal automorphic representations of $\GL_{2n}(\BA_{\RF})$. They also established the non-vanishing on $\mathrm{Speh}(\sigma,2)$ attached to every cuspidal automorphic representation $\sigma$ of $\GL_n(\BA_{\RF})$. In their companion paper \cite{JR92b}, they proposed a relative trace formula comparison between a relative Kuznetsov trace formula for $\Sp_{2n}\backslash\GL_{2n}$ and the Kuznetsov trace formula of $\GL_n$, and proved the smooth transfer and the fundamental lemma. O. Offen~\cite{Off06,Off06b} subsequently characterized the distinguished discrete spectrum, proving that $\mathrm{Speh}(\sigma,d)$ admits a nonzero symplectic period if and only if $d$ is even. S. Yamana~\cite{Yam14} extended this result to the continuous spectrum. E. Lapid and O. Offen~\cite{LO22} established an explicit Plancherel formula for the space of nondegenerate alternating forms over a non-Archimedean local field.

On the other hand, symplectic periods on unitary groups are less well understood. S. Dijols and D. Prasad~\cite{DP19} proved that symplectic periods for the quasi-split unitary group vanish on every cuspidal automorphic representation. They also established the corresponding local vanishing theorem for supercuspidal representations, proved independently by A. Mitra and O. Offen~\cite{MO17}. More recently, K. Wang and Y. Xin~\cite{WX24} showed that only cuspidal data whose Levi subgroup is conjugate into the Siegel Levi $\Res_{\RE/\RF}\GL_n$ can contribute to the $\Sp_{2n}$-distinguished automorphic spectrum.

In this paper, we propose a relative trace formula comparison to study symplectic periods of quasi-split unitary groups. The comparison is motivated by \cite[Conjecture 3]{DP19} and the characterization of the base change from $\RU_{n,n}$ through the non-vanishing of the twisted Flicker-Rallis period. In Section~\ref{sec_rtfc}, we compare the relative trace formulas attached to
\[
\Sp_{2n,\RF}\backslash\RU_{n,n}/\Sp_{2n,\RF}\;\mathrm{and}\;\Sp_{2n,\RE}\backslash\GL_{2n,\RE}/(\GL_{2n,\RF},\eta\circ\det),
\]
where $\eta$ is the quadratic Hecke character associated to the quadratic field extension $\RE/\RF$. We will also establish smooth transfer and the fundamental lemma for this comparison and prove the equality of the full geometric sides for matching test functions.

\subsection{Relative Trace Formula Comparison}\label{sec_rtfc}

Let $\RF$ be a global field. In general, let $\BG$ be a reductive group over $\RF$ and $\BH_1, \BH_2$ be two subgroups of $\BG$. Let $\chi$ be an automorphic character of $\BH_2$. In this paper, we will specialize to the cases that
\begin{equation} \label{quadruple}
(\BG,\BH_1,\BH_2,\chi)=(\RU_{n,n}, \Sp_{2n},\Sp_{2n},1)\;\mathrm{and}\;(\GL_{2n,\RE},\Sp_{2n,\RE},\GL_{2n,\RF},\eta\circ\det ).
\end{equation}

	For $f\in\CS(\BG(\BA_{\RF}))$, let 
	\[
	K_f(x,y):=\sum_{\gamma\in\BG(\RF)}f(x^{-1}\gamma y)
	\]
    be the kernel function. Consider the period integral of the kernel function
	\[
\int_{[\BH_2]}\int_{[\BH_1]}K_f(x,y)\chi(y)\ud x \ud y,
	\]
    where we use Tamagawa measures by fixing rational volume forms; see Section~\ref{sec_notations}. According to Corollary~\ref{cor_conv}, the above integral is absolutely convergent and can be unfolded to
	\begin{align*}
	\int_{[\BH_2]}\int_{\BH_1(\BA_{\RF})}	\sum_{\gamma \in \BH_1(\RF)\backslash\BG(\RF) }f(x^{-1}\gamma y)\chi(y)\ud x\ud y.
	\end{align*}
	Let $\displaystyle{f_1(g):=\int_{\BH_1(\BA_{\RF})}f(x^{-1}g)  \ud x }$. It is a Schwartz function on $\BX=\BH_1\backslash\BG$ according to \cite[Section 2.6]{Fol95} and \cite[Theorem B.2.4]{AG09} under the assumption that $\BX(\RF)=\BH_1(\RF)\backslash\BG(\RF)$, which holds for the cases considered in the paper. The regular semisimple contribution is 
	\begin{align*}
		&\int_{[\BH_2]} \sum_{\gamma\in \BX^{\rss}(\RF)} f_1(\gamma y)\chi(y)  \ud y\\
		&=\int_{[\BH_2]}\sum_{\gamma \in \BX^{\rss}(\RF)/\BH_2(\RF)}\sum_{\delta\in\BH_{2,\gamma}(\RF)\backslash \BH_2(\RF)}f_1(\gamma \delta y)\chi(y)\ud y\\
		&=\sum_{\gamma \in \BX^{\rss}(\RF)/\BH_2(\RF)}\vol([\BH_{2,\gamma}])\int_{\BH_{2,\gamma}(\BA_{\RF})\backslash\BH_{2}(\BA_{\RF})}f_1(\gamma y)\chi(y)\ud y.
	\end{align*}
	Note that the last integral is $\chi^{-1}$-equivariant, so we have to choose transfer factors $\{\Delta_{\nu}\}$ as in Section~\ref{sec_smoothmatching}, a family of functions on $\BX(\RF_{\nu})$ indexed by places $\nu$ of $\RF$, such that
	\begin{itemize}
    \item [(1)] if $s\in\BX(\RF)$ is regular semisimple, then
    \[
    \prod_{\nu}\Delta_{\nu}(s)=1;
    \]
    \item [(2)] for any $y\in\BH_2(\RF_{\nu})$ and $s\in\BX(\RF_{\nu})$, we have $\Delta_{\nu}(s. y)=\chi^{-1}_{\nu}(y)\Delta_{\nu}(s)$.
   	\end{itemize}   
According to Proposition~\ref{prp_rss}, for regular semisimple elements $\gamma\in\BX^{\rss}(\RF)$, $\vol([\BH_{2,\gamma}])=1$, and we have the Euler product
\[
\int_{\BH_{2,\gamma}(\BA_{\RF})\backslash\BH_{2}(\BA_{\RF})}f_1(\gamma y)\chi(y)\ud y=\prod_{\nu}\int_{\BH_{2,\gamma}(\RF_{\nu})\backslash\BH_{2}(\RF_{\nu})}f_{1,\nu}(\gamma y_{\nu})\chi_{\nu}(y_{\nu})\ud_{\nu} y_{\nu},
\]
when $f_1=\otimes_{\nu}^{\prime}f_{1,\nu}$. 

Let $\CA:=\BX\sslash\BH_2$, and let $\pi:\BX\rightarrow\CA$ be the canonical quotient map. Then according to Proposition~\ref{prp_rss}, when $a\in\CA(\RF)$ is regular semisimple, $\pi^{-1}(a)(\RF)$ is a single $\BH_2(\RF)$-orbit, hence the contribution of regular semisimple elements can be written as
\[
\sum_{a\in\CA(\RF)^{\rss}}\prod_{\nu}\int_{\BH_{2,\gamma}(\RF_{\nu})\backslash\BH_{2}(\RF_{\nu})}f_{1,\nu}(\gamma y_{\nu})\chi_{\nu}(y_{\nu})\ud_{\nu} y_{\nu},
\]
where $\gamma \in \pi^{-1}(a)(F)$.
According to Proposition~\ref{prp_git},  the spaces $\BX$ associated to the two quadruples in \eqref{quadruple}, denoted by $\RX$ and $\RX^\prime$ respectively, share the same quotient $\CA$. Using the notation in Definition~\ref{dfn_localorbint} for local orbital integrals, by Theorems \ref{thm_smmatch} and \ref{thm_fl}, for any $f=\otimes_{\nu}f_{\nu}\in\CS(\RX(\BA))$ there is some $f^{\prime}=\otimes_\nu f^{\prime}_{\nu}\in\CS(\RX^{\prime}(\BA))$ such that $f_\nu$ and $f_\nu^\prime$ match at every place $\nu$ and vice versa, and consequently
\[
\sum_{a\in\CA(\RF)^{\rss}}\prod_{\nu}\CO_a^{\RH}(f_{\nu})=\sum_{a\in\CA(\RF)^{\rss}}\prod_{\nu}\CO_a^{\RH_2^{\prime},\eta}(f_{\nu}^{\prime}).
\]
Moreover, Theorem~\ref{thm_full} gives the equality of the full geometric expansions.

\subsection{The Organization of the Paper}

In Section~\ref{sec_orbit}, we describe the $\Sp_{2n,\RF}$-orbits on \(\Sp_{2n,\RF}\backslash\RU_{n,n}\) and the \(\GL_{2n,\RF}\)-orbits on \(\Sp_{2n,\RE}\backslash\GL_{2n,\RE}\), and identify the corresponding invariant-theoretic quotients with a common affine variety $\CA$. In Section~\ref{sec_smoothmatching}, we establish smooth transfer between the two spaces. Section~\ref{sec_fl} is devoted to the proof of the fundamental lemma, first for the unit elements and then for the full spherical Hecke algebra. Finally, in Section~\ref{sec_comparison}, we establish the full geometric comparison of the two relative trace formulas.

\subsection{Notation}\label{sec_notations}
Unless otherwise specified, all local fields are of characteristic zero and all global fields are number fields.
\begin{itemize}
    \item When $\RF$ is a non-Archimedean local field, we use $\Fo_{\RF}$ to denote the ring of integers, $\Fp_{\RF}$ the maximal ideal of $\Fo_{\RF}$, $\varpi$ a uniformizer, and $\kappa_{\RF}$ the residue field. When $\RF$ is a global field, we use $\nu$ to denote a place and $\RF_{\nu}$ the completion at $\nu$. We will write $\Fo_{\nu}:=\Fo_{\RF_{\nu}}$, $\Fp_{\nu}:=\Fp_{\RF_{\nu}}$, $\varpi_{\nu}$ for a uniformizer of $\RF_\nu$ and $\kappa_{\nu}:=\Fo_{\nu}/\Fp_{\nu}$. 
    \item When $\RF$ is a global field, we will use $\BA_{\RF}$ to denote the ring of adeles. If $S$ is a finite set of places of $\RF$, we will write
    \[
    \BA_{S}:=\prod_{\nu\in S}\RF_{\nu},\;\mathrm{and}\;\BA^{S}:=\prod_{\nu\notin S}\nolimits^{\prime}\RF_{\nu}.
    \]
	\item $\RE=\RF[\delta]$ is a quadratic extension of a global field $\RF$ or a quadratic \'etale algebra over a local field $\RF$,   with $\delta\in\RE^\times$ a trace zero element, $\eta$ the associated quadratic character of $\RF^\times\backslash\BA_{\RF}^{\times}$ (resp. $\RF^{\times}$) when $\RF$ is a global (resp. local) field. When $\RE/\RF$ is local spit, $\eta$ is trivial. Fix a character $\widetilde{\eta}$ of $\RE^\times\backslash\BA_{\RE}^{\times}$ (resp. $\RE^{\times}$) extending $\eta$ when $\RE$ is a global (resp. local) field.
	\item $\RV\cong\RF^{2n}$ a symplectic space over $\RF$ defined by $\RJ=\begin{pmatrix}
	 &\RI_n \\ -\RI_n & 
     \end{pmatrix}$.
     \item  $\RV_{\RE}:=\RV\otimes_{\RF}\RE\cong\RE^{2n}$, which has a symplectic form defined by $\RJ$ and a Hermitian form defined by $\delta\RJ$.
     \item $\RG=\RU(\RV_{\RE})=\RU_{n,n}$ the unitary group of $\RV_{\RE}$ defined over $\RF$, $\RH=\Sp(\RV)=\Sp_{2n,\RF}$ the symplectic group of $\RV$, which is naturally a subgroup of $\RG$. Let $\RX=\RH\backslash\RG$.
     \item $\RG^{\prime}=\Res_{\RE/\RF}(\GL(\RV_{\RE}))=\GL_{2n,\RE}$, $\RH_1^{\prime}=\Res_{\RE/\RF}(\Sp(\RV_{\RE}))=\Sp_{2n,\RE}$, and $\RH_2^{\prime}=\GL(\RV)=\GL_{2n,\RF}$. Let $\RX^{\prime}=\RH_1^{\prime}\backslash\RG^{\prime}$.
     \item When $\BG$ is a reductive group over a global field $\RF$, we will always equip $\BG(\BA_{\RF})$ with the right-invariant Tamagawa measure. We fix a right-invariant rational volume form $\omega_{\BG}$ on $\BG$ together with a nontrivial additive character $\psi=\otimes^{\prime}_{\nu}\psi_{\nu}$ of $\BA_{\RF}/\RF$, then we have the associated local Haar measure $|\omega_{\BG}|_{\psi_{\nu}}$ on $\BG(\RF_{\nu})$. Then there is an Artin-Tate $L$-function $L_{\BG}(s)$ with local $L$-factor $L_{\BG,\nu}(s)$ at the place $\nu$ such that when $\BG$ is defined over $\Fo_{\nu}$
     \[
     \int_{\BG(\Fo_{\nu})}|\omega_{\BG}|_{\psi_{\nu}}=L_{\BG,\nu}(0)^{-1}
     \]
     for almost all $\nu$. For the unramified calculations, we use the Haar measure $dg_{\nu}=L_{\BG,\nu}(0)|\omega_{\BG}|_{\psi_{\nu}}$ as we have
     \[
     \ud g=\frac{1}{L_{\BG}^*(0)}\prod_{\nu}L_{\BG,\nu}(0)|\omega_{\BG}|_{\psi_{\nu}},
     \]
     where $L_{\BG}^*(0)$ is the leading coefficient in the Laurent expansion of $L_{\BG}(s)$ at $s=0$. See \cite[Section 2.3]{BPCZ22}.
     \item Let $\BG$ act on $\BX$ from the right, then for a function $h$ on $\BG(\RF)$ and $f$ on $\BX(\RF)$, the convolution is defined using the convention that
     \[
     f\star h(x):=\int_{\BG(\RF)}f(x.g^{-1})h(g)\ud g
     \]
     whenever it converges.
     \item If $\BX$ is a smooth variety over a local field $\RF$, we will use $\CS(\BX(\RF))$ to denote the space of Schwartz functions on $\BX(\RF)$, which is the space of locally constant functions with compact support when $\RF$ is non-Archimedean, and is the space of Schwartz functions on the underlying Nash manifold in the sense of \cite{AG08}. We use $\CS(\BX(\BA_{\RF})):=\otimes^{\prime}_{\nu}\CS(\BX(\RF_{\nu}))$.
\end{itemize}
\subsection{Acknowledgements}
We thank Pierre-Henri Chaudouard, Solomon Friedberg, Dihua Jiang, Huajie Li, Chong Zhang and Lei Zhang for many helpful discussions.

This work was initiated during the first author's visit to the Institute for Advanced Study in Mathematics at Zhejiang University and was completed in part during a subsequent visit to Professor Chong Zhang at Nanjing University. The first author is grateful to both institutions for their warm hospitality and for providing a stimulating research environment. The second author was supported in part by the National Natural Science Foundation of China No. 12526208.

The authors acknowledge using an AI assistant in completing this work. In particular, the AI assistant provided the proof of Theorem~\ref{thm_flhk} and helped work out the details of several other proofs. The authors prepared the final exposition and take full responsibility for the mathematical content of this paper.

\section{Comparison of Orbits}\label{sec_orbit}

In this section, let $\RE/\RF$ be any quadratic field extension. It is known that $\RX^{\prime}$ can be identified with the space of nondegenerate skew-symmetric matrices over $\RE$.
\begin{prp}
    \[
\RX(\RF)=\{ x\in \GL_{2n}(\RE)\mid x\overline{x}=1 ,\; {^t(\RJ x) }=-\RJ x  \}.
    \] 
\end{prp}

\begin{proof}
    Consider the map $\RG\rightarrow\GL_{2n,\RE}: g\mapsto \overline{g}^{-1}g$. For $x=\overline{g}^{-1}g$ with $g\in \RG(\RF)$  , it is clear that $ x \overline{x}= \overline{g}^{-1}g g^{-1} \overline{g}=1$. Since $g\in\RG(\RF)$, we have $g^{-1}\in\RG(\RF)$ and $\overline{g}^{-1}\in\RG(\RF)$, and hence $x=\overline{g}^{-1}g\in\RG(\RF)$. Therefore we have
	\[
	{^t\overline{x}}\RJ x=\RJ,\;\mathrm{and}\;\overline{x}x=1.
	\] 
	Combining these identities, we have
	\[
	x^{-1}=\overline{x}=\RJ^{-1}\cdot  {^t\overline{x}}\cdot \RJ ,
	\]
	which implies $\RJ x$ is skew-symmetric.

    On the other hand, let $x\in\GL_{2n}(\RE)$ such that $\overline{x}x=1$ and ${^t(\RJ x)}=-\RJ x$. Then according to Hilbert 90, there is some $y\in\GL_{2n}(\RE)$ such that $x=\overline{y}y^{-1}$. Consider $z:={^ty}\RJ xy$. Then we have
    \[
    z={^ty}\RJ\overline{y}\;\mathrm{and}\; \overline{z}=z.
    \]
    Then $z$ is a nondegenerate skew-symmetric matrix over $\RF$, hence there is some $A\in\GL_{2n}(\RF)$ such that ${^tA}zA=\RJ$. Let $g:=yA$, then we have
    \[
    {^t\overline{g}}\RJ g=\RJ\;\mathrm{and}\;\overline{g}g^{-1}=x.
    \]
    Thus $g^{-1}$ maps to $x$, proving surjectivity. Finally, it is clear that any two $g_1,g_2\in\RG(\RF)$ have the same image if and only if $g_1g_2^{-1}\in\RH(\RF)$.
\end{proof}

For any $x\in\RX(\RF)$ and $x^{\prime}\in\RX^{\prime}(\RF)$, let
\[
Q_x(\RT):=\frac{\Pf(\RJ (\RT\,\RI_{2n}-x)  )}{\Pf(\RJ)},\;\mathrm{and}\;Q_{x^{\prime}}(\RT):=\frac{\Pf(\RT \overline{x^{\prime}}-x^{\prime})}{\Pf(\overline{x^{\prime}})},
\]
where $\Pf$ is the Pfaffian. Then we have
\[
Q_x(\RT)^2=\det(\RT\,\RI_{2n}-x)\;\mathrm{and}\;Q_{x^{\prime}}(\RT)^2=\det(\RT\,\RI_{2n}-\overline{x^{\prime}}^{-1} x^{\prime}).
\]
Let $\Fq:=\{s \in \End(\RV)\mid {^t(\RJ s)}=-\RJ s   \}$ and $\Fq^{\times}$ be the subvariety consisting of invertible elements. Note that $\Sp_{2n,\RF}$ acts on $\Fq$ by conjugation $\Fq\times\Sp_{2n,\RF}\ni (s,g)\mapsto g^{-1}s g\in\Fq$.

\begin{prp}\label{prp_git}
    Let $\CA$ be the affine variety over $\RF$ consisting of monic polynomials $Q$ of degree $n$ with coefficients in $\RE$ such that $Q(0)\neq0$ and 
    \[
    \overline{Q}(\RT)=Q(0)^{-1}\RT^nQ(\RT^{-1}).
    \]
    Then $\pi:x\mapsto Q_x$ and $\pi^{\prime}:x^{\prime}\mapsto Q_{x^{\prime}}$ induce isomorphisms
    \[
    \RX\sslash\RH \cong \CA\;\mathrm{and}\;\RX^{\prime}\sslash\RH_2^{\prime}\cong\CA.
    \]
\end{prp}

\begin{proof}
    Note that for $x\in\RX(\RF)$, both $\overline{Q_x}$ and $Q_x(0)^{-1}\RT^nQ_x(\RT^{-1})$ are monic polynomials with square $\det(\RT-x^{-1})$, hence they are equal. Similarly for $x^{\prime}\in\RX^{\prime}(\RF)$, both $\overline{Q_{x^{\prime}}}$ and $Q_{x^{\prime}}(0)^{-1}\RT^nQ_{x^{\prime}}(\RT^{-1})$ are monic polynomials with square $\det(\RT\,\RI_{2n}-\overline{x^{\prime}}(x^{\prime})^{-1} )$. Also it is clear that 
    \[
    x\mapsto Q_x\;\mathrm{and}\; x^{\prime}\mapsto Q_{x^{\prime}}
    \]
factor through $\RX\sslash\RH$ and $\RX^{\prime}\sslash\RH_2^{\prime}$ respectively.

To show the above morphisms are isomorphisms, let us work over the algebraic closure $\overline{\RF}$ of $\RF$. Fix an identification $\RE\otimes_{\RF}\overline{\RF}\cong\overline{\RF}\times\overline{\RF}$ such that the conjugation of $\RE/\RF$ interchanges the two factors of $\overline{\RF}$. Then we have
\[
\CA_{\overline{\RF}}=\{ (Q(\RT), Q(0)^{-1}\RT^nQ(\RT^{-1})    ) \mid Q(0 )  \neq 0\},
\]
and the projection to the first factor identifies $\CA_{\overline{\RF}}$ with the space of monic polynomials of degree $n$ with nonzero constant terms over $\overline{\RF}$.

Let us first show that $\RX\sslash\RH\cong\CA$. Under the above $\RE\otimes_{\RF}\overline{\RF}\cong\overline{\RF}\times\overline{\RF}$,
\[
\RX_{\overline{\RF}}=\{ (s,s^{-1})\mid s \in\GL_{2n}(\overline{\RF}),\; {^t(\RJ s)}=-\RJ s \}\cong \{s\in\GL_{2n,\overline{\RF}}\mid  {^t(\RJ s)}=-\RJ s \}=\Fq^{\times}_{\overline{\RF}}.
\]

Consider the diagonal subvariety $\RD$ defined over $\overline{\RF}$ consisting of 
\[\diag(t_1,\cdots,t_n,t_1,\cdots,t_n)\;\mathrm{with}\; t_i\in\overline{\RF}^{\times} \;\mathrm{for}\; 1\leq i\leq n.\]
Note that $\Sp_{2n,\overline{\RF}}$-conjugates of $\RD$ are dense in $\RX_{\overline{\RF}}$, then we have an injection by restriction
\[
\overline{\RF}[\RX_{\overline{\RF}}]^{\Sp_{2n,\overline{\RF}}}\hookrightarrow\overline{\RF}[t_1^{\pm},\cdots,t_n^{\pm}]^{\FS_n},
\]
where $\FS_n$ is the symmetric group on $n$ letters. We have
\[
\overline{\RF}[t_1^{\pm},\cdots,t_n^{\pm}]^{\FS_n}=\overline{\RF}[s_1,\cdots,s_{n-1},s_n^{\pm}],
\]
where $s_i$ is the elementary symmetric function of degree $i$. Since elementary symmetric functions are restrictions of coefficients of $Q(\RT)$, we see $\RX\sslash\RH\cong\CA$.

As for $\RX^{\prime}$, note that $\RX^{\prime}_{\overline{\RF}}$ consists of pairs $(x_1^{\prime},x_2^{\prime})$ of nondegenerate skew-symmetric matrices and $\RH_{2,\overline{\RF}}^{\prime}$ acts by the diagonal action. Consider the embedding 
\[
\Fq_{\overline{\RF}}^\times\hookrightarrow\RX^{\prime}_{\overline{\RF}}:s\mapsto (\RJ s,\RJ),
\]
whose image generates $\RX^{\prime}_{\overline{\RF}}$ under the action of $\RH_{2,\overline{\RF}}^{\prime}$. As the stabilizer of $\RJ$ in $\RH_{2,\overline{\RF}}^{\prime}$ is $\RH_{\overline{\RF}}$, we get an injection
\[
\overline{\RF}[\RX_{\overline{\RF}}^{\prime}]^{\RH_{2,\overline{\RF}}^{\prime}}\hookrightarrow \overline{\RF}[\Fq^{\times}_{\overline{\RF}}]^{\Sp_{2n,\overline{\RF}}}\cong\overline{\RF}[\RX_{\overline{\RF}}]^{\RH_{\overline{\RF}}}.
\]
Note that under this injection, $Q_{(\RJ s,\RJ)}=Q_{(s,s^{-1})}$, hence we have an isomorphism and then $\RX^{\prime}\sslash\RH_2^{\prime}\cong\CA$.
\end{proof}

Let us recall that 
\begin{dfn}
    For a reductive group $\BG$ acting on an affine variety $\BX$ over a field $\RF$ of characteristic zero, $x\in\BX(\RF)$ is called
  \begin{itemize}
      \item \emph{semisimple} if $x\BG$ is Zariski closed in $\BX$;
      \item \emph{regular} if the stabilizer $\BG_x$ has the minimal dimension.
  \end{itemize}
  Write $\BX^{\rss}(\RF)$ for the subset of regular semisimple elements.
\end{dfn}

\begin{prp}\label{prp_rss}
    $x\in\RX(\RF)$ (resp. $x^{\prime}\in\RX^{\prime}(\RF)$) is regular semisimple if and only if $Q_x$ (resp. $Q_{x^{\prime}}$) is separable. In this case, $\pi^{-1}(\pi(x))$ (resp. $(\pi^{\prime})^{-1}(\pi^{\prime}(x^{\prime}))$) is a single $\RH$ (resp. $\RH_2^{\prime}$)-orbit. Moreover, if $Q$ is separable, the stabilizer of any point in the fiber is isomorphic to 
    \[
    \Res_{(\RE[\RT,\RT^{-1}]/(Q(\RT)))^{\Gal(\RE/\RF)}/\RF}\SL_2,
    \]
    where $\Gal(\RE/\RF)$ acts on $\RE$ by the natural action, and sends $\RT$ to $\RT^{-1}$.
\end{prp}

\begin{proof}
    Over $\overline{\RF}$, let us use the coordinates in the proof of Proposition~\ref{prp_git}. Let $s\in\Fq_{\overline{\RF}}$ be such that $(s,s^{-1})=x$ or $(\RJ s,\RJ)$ is in the same $\RH_{2,\overline{\RF}}^{\prime}$-orbit of $x^{\prime}$ as in the proof of Proposition~\ref{prp_git}. Then in both cases, the image in $\CA_{\overline{\RF}}$ is 
    \[
    Q:=\frac{\Pf(\RJ (\RT-s)  )}{\Pf(\RJ)}
    \]
    if we identify $\CA_{\overline{\RF}}$ with the space of monic polynomials of degree $n$ with nonzero constant terms over $\overline{\RF}$.

Suppose first that $Q$ is separable, then each generalized eigenspace of $s$ has dimension $2$. As $s$ is self-adjoint with respect to the alternating form defined by $\RJ$, distinct generalized eigenspaces are orthogonal. Also note that on a two-dimensional symplectic space every self-adjoint operator is a scalar. Therefore, if $\lambda_1,\cdots,\lambda_n$ are the roots of $Q$, there is a symplectic basis under which $s$ is of the form
\[
\diag(\lambda_1,\cdots,\lambda_n,\lambda_1,\cdots,\lambda_n).
\]
Consequently, there is only a single orbit in the fiber $\pi^{-1}(Q)$ or $(\pi^{\prime})^{-1}(Q)$, hence the orbit is closed. Moreover, it is clear that in this case the dimension of the stabilizer is $3n$.

Conversely, write $\displaystyle{Q(\RT)=\prod_{i=1}^r(\RT-\lambda_i)^{m_i}}$ with $\lambda_i\neq\lambda_j\in\overline{\RF}$ for $i\neq j$ and $\displaystyle{\sum_{i=1}^rm_i=n}$. Let $\displaystyle{Q^*(\RT):=\prod_{i=1}^r(\RT-\lambda_i)}$. Then in both cases, $Q^*=0$ defines the unique closed orbit within the fiber of $Q$. Moreover, it is easy to see that the dimension of the stabilizer of any point in this closed orbit is
\[
\sum_{i=1}^r\dim \Sp_{2m_i}=\sum_{i=1}^rm_i(2m_i+1)\geq 3n,
\]
and the equality holds if and only if $m_i=1$ for each $1\leq i\leq r$.

Finally, let us show that if $x\in\RX(\RF)$ (resp. $x^{\prime}\in\RX^{\prime}(\RF)$) and $Q_x$ (resp. $Q_{x^\prime}$) is separable, then $\pi^{-1}(Q_x)(\RF)$ (resp. $(\pi^{\prime})^{-1}(Q_{x^{\prime}})(\RF)$) is a single orbit under the action of $\RH(\RF)$ (resp. $\RH_{2}^{\prime}(\RF)$). To see this, let $s=x$ or $s:=\overline{x^{\prime}}^{-1}x^{\prime}$. Since $\overline{s}=s^{-1}$, the degree $n$ \'etale extension $\RE[s]$ over $\RE$ is stable under conjugation. Then $\RL:=\RE[s]^{\Gal(\RE/\RF)}$ is an \'etale extension of degree $n$ over $\RF$, and $\RV$ is a free module of rank $2$ over $\RL$. Then the stabilizer is just $\Res_{\RL/\RF}\SL_2$, and there is only a single rational orbit as $\RH^1(\RF,\Res_{\RL/\RF}\SL_2)=1$.
\end{proof}

\begin{dfn}
    Let $\CA^{\rss}(\RF)$ be the subset of $\CA(\RF)$ consisting of the separable polynomials. 
 \end{dfn}

Fix $\lambda\in\RF$, and write $\alpha=\delta-\lambda$. Define
\[
\RX_{\lambda}:=\{x\in\RX\mid  \alpha-\overline{\alpha}x \;\mathrm{is}\;\mathrm{invertible} \},
\]
and
\[
\RX^{\prime}_{\lambda}:=\{ x^{\prime}\in\RX^{\prime}\mid \frac{x^{\prime}+\overline{x^{\prime}}}{2}+\lambda \frac{x^{\prime}-\overline{x^{\prime}}}{2\delta} \;\mathrm{is}\;\mathrm{invertible}  \}.
\]
It is clear that $\RX_{\lambda}$ is an open subvariety of $\RX$ stable under the action of $\RH$ and $\RX_{\lambda}^{\prime}$ is an open subvariety of $\RX^{\prime}$ stable under the action of $\RH_2^{\prime}$. 

\begin{lem}\label{lem_chart}
    Let 
    \[
    \CA_{\lambda}:=\{Q\in\CA\mid Q\left(\frac{\alpha}{\overline{\alpha}}  \right)  \neq 0 \}.
    \]
    Then $\RX_{\lambda}=\pi^{-1}(\CA_{\lambda})$ and $\RX_{\lambda}^{\prime}=(\pi^{\prime})^{-1}(\CA_{\lambda})$.
\end{lem}

\begin{proof}
    Note that
    \[
    \det(\alpha-\overline{\alpha}x)=\overline{\alpha}^{2n}\det\left(    \frac{\alpha}{\overline{\alpha}}-x  \right)=\overline{\alpha}^{2n}Q_x\left(  \frac{\alpha}{\overline{\alpha}}  \right)^2.
    \]
    Then by definition $\RX_{\lambda}=\pi^{-1}(\CA_{\lambda})$.

    For $x^{\prime}\in\RX^{\prime}$, let 
    \[
    \sigma:=\frac{x^{\prime}+\overline{x^{\prime}}}{2}\;\mathrm{and}\;\tau:=\frac{x^{\prime}-\overline{x^{\prime}}}{2\delta}.
    \]
    Then we have $\displaystyle{\sigma+\lambda\tau=\frac{\overline{\alpha}}{2\delta}\left(  \frac{\alpha}{\overline{\alpha}} \overline{x^{\prime}} -x^{\prime}  \right)}$, hence
    \[
    \det(\sigma+\lambda\tau)=\left( \frac{\overline{\alpha}}{2\delta}   \right)^{2n}\det(\overline{x^{\prime}})Q_{x^{\prime}}\left(  \frac{\alpha}{\overline{\alpha}} \right)^2,
    \]
    which proves $\RX^{\prime}_{\lambda}=(\pi^{\prime})^{-1}(\CA_{\lambda})$.
\end{proof}

Write
\[
\Fq^{\lambda}:=\{s \in\Fq\mid  1+\alpha s\;\mathrm{and}\;1+\overline{\alpha}s\;\mathrm{are}\;\mathrm{invertible}      \}.
\]

\begin{lem}\label{lem_chartcomparison}
\begin{enumerate}
    \item   We have an $\RH$-equivariant isomorphism
\[
\CC_{\lambda}:\Fq^{\lambda}\rightarrow\RX_{\lambda}:s \mapsto (1+\alpha s)(1+\overline{\alpha}s)^{-1},
\]
whose inverse is given by
\[
\RX_{\lambda}\rightarrow\Fq^{\lambda}:x\mapsto (\alpha-\overline{\alpha}x)^{-1}(x-1).
\]
\item The map
\[
\CC_{\lambda}^{\prime}:\Fq^{\lambda}\rightarrow\RX^{\prime}_{\lambda}:s \mapsto\RJ(1+\alpha s)
\]
induces a bijection between the set of $\RH$-orbits of $\Fq^{\lambda}$ and the set of $\RH_2^{\prime}$-orbits of $\RX_{\lambda}^{\prime}$.
\end{enumerate}
 
\end{lem}

\begin{proof}
    $(1)$ can be checked directly. As for $(2)$, write $x^{\prime}=\sigma+\delta\tau$ as in the proof of Lemma~\ref{lem_chart}. Then we have $x^{\prime}=(\sigma+\lambda\tau)+\alpha\tau$. Choose $g\in\RH_2^{\prime}$ such that ${^t g}(\sigma+\lambda\tau)g=\RJ$ and let 
    \[
    s:=\RJ^{-1}\cdot {^t g}\cdot \tau \cdot g\in\Fq.
    \]
    then we have
    \[
    {^tg}x^{\prime} g=\RJ(1+\alpha s),
    \]
which also implies that $s\in\Fq^{\lambda}$. Conversely, for any $s\in\Fq^{\lambda}$, it is clear that $\RJ(1+\alpha s)\in\RX^{\prime}_{\lambda}.$

Suppose there is some $g\in\RH_2^{\prime}$ such that ${^tg}\RJ(1+\alpha s_1) g=\RJ(1+\alpha s_2)$. Comparing coefficients in the $\RF$-basis $\{1,\alpha\}$ of $\RE$ gives
\[
^tg\RJ g=\RJ\;\mathrm{and}\;{^tg}\RJ s_1g=\RJ s_2.
\]
Then we have $g\in\RH$ and $s_2=g^{-1}s_1g$.
\end{proof}

\begin{prp}\label{prp_geotr}
    \[
\CT_{\lambda}:\RX_{\lambda}\times^{\RH}\RH_2^{\prime}\rightarrow\RX_{\lambda}^{\prime}:[(x,g)]\mapsto (\CC_{\lambda}^{\prime}\circ\CC_{\lambda}^{-1})(x).g
\]
is an $\RH_2^{\prime}$-equivariant isomorphism over $\CA_{\lambda}$. 
\end{prp}

\begin{proof}
    This is a direct consequence of Lemma~\ref{lem_chart} and Lemma~\ref{lem_chartcomparison}.
\end{proof}

\section{Smooth Matching}\label{sec_smoothmatching}

In this section, let $\RE$ be a quadratic \'etale algebra over a local field $\RF$, i.e., $\RE=\RF\times\RF$ or $\RE/\RF$ is a quadratic field extension.
\begin{dfn}[Transfer factor]
    For $x^{\prime}\in\RX^{\prime}(\RF)$, define the transfer factor
    \[
    \Delta(x^{\prime}):=\widetilde{\eta}\left( \frac{\Pf(x^{\prime})}{\Pf(\RJ)}   \right).
    \]
\end{dfn}

Since for any $g\in\RH_2^{\prime}$ and $x^{\prime}\in\RX^{\prime}$, $\Pf({^tg}x^\prime g)=\det(g)\Pf(x^\prime)$, we have 
\[
\Delta(x^\prime.g)=\eta(\det g)\Delta(x^\prime).
\]

\begin{dfn}\label{dfn_localorbint}
    
    For regular semisimple $x\in\RX$ and $x^{\prime}\in\RX^{\prime}$, Schwartz functions $f$ on $\RX$ and $f^{\prime}$ on $\RX^{\prime}$, define the orbital integrals
    \begin{itemize}
        \item \[
        \CO^{\RH}_x(f):=\int_{\RH_x\backslash\RH}f(x.g)\ud g;
        \]
        \item \[
        \CO^{\RH_2^{\prime},\eta}_{x^{\prime}}(f^{\prime}):=\int_{(\RH_2^{\prime})_{x^{\prime}}\backslash\RH_2^{\prime}}f^{\prime}(x^{\prime}.g)\eta(\det g) \ud g,
        \]
    \end{itemize}
    where for $x'=\CC_{\lambda}^{\prime}\circ \CC_{\lambda}(x)$ the identification $\RH_x = (\RH^\prime_2)_{x'}$ respects the chosen Haar measures used in the quotient measures.
    Then for any $Q\in\CA^{\rss}(\RF)$, we define
    \[
    \CO_{Q}^{\RH}(f):=\CO_x^{\RH}(f)
    \]
    for any $x\in\pi^{-1}(Q)$, and similarly $\CO_{Q}^{\RH_2^{\prime},\eta}(f^{\prime}):=\Delta(x^{\prime})\CO_{x^{\prime}}^{\RH_2^{\prime},\eta}(f^{\prime})$ for any $x^\prime\in (\pi')^{-1}(Q)$.
\end{dfn}

\begin{dfn}[Smooth matching]\label{dfn_smmatch}
    We say $f$ and $f^{\prime}$ match if for any pair of regular semisimple elements $x\in\RX$ and $x^{\prime}\in\RX^{\prime}$ such that $Q_x=Q_{x^{\prime}}$,
    \[
    \CO^{\RH}_x(f)=\Delta(x^{\prime})\CO^{\RH_2^{\prime},\eta}_{x^{\prime}}(f^{\prime}).
    \]
\end{dfn}

\begin{thm}\label{thm_smmatch}
    For any $f\in\CS(\RX(\RF))$, there is some $f^{\prime}\in\CS(\RX^{\prime}(\RF))$ such that $f$ and $f^{\prime}$ match, and vice versa.
\end{thm}

\begin{proof}
    For any $f^{\prime}\in\CS(\RX^{\prime}(\RF))$, and regular semisimple $x^{\prime}\in\RX^{\prime}(\RF)$ consider the usual orbital integral
    \[
    \CO_{x^{\prime}}^{\RH_2^{\prime}}(f^{\prime}):=\int_{(\RH_2^{\prime})_{x^{\prime}}\backslash\RH_2^{\prime}}f^{\prime}(x^{\prime}.g)\ud g,
    \]
    then we have 
    \[
     \CO_{x^{\prime}}^{\RH_2^{\prime}}(\Delta f^{\prime})=\Delta(x^{\prime})\CO_{x^{\prime}}^{\RH_2^{\prime},\eta}(f^{\prime}).
    \]
    Noting that multiplication by $\Delta$ is an automorphism of $\CS(\RX^{\prime}(\RF))$, it suffices to prove the smooth matching for untwisted orbital integrals.

    Fix $\lambda\in\RF$. According to Proposition~\ref{prp_geotr}, we have an isomorphism \[
    \CT_{\lambda}:\RX_{\lambda}\times^{\RH}\RH_2^{\prime}\rightarrow\RX_{\lambda}^{\prime}:[(x,g)]\mapsto (\CC_{\lambda}^{\prime}\circ\CC_{\lambda}^{-1})(x).g.
    \]
   Define
    \[
    p_{\lambda}:\CS(\RX_{\lambda}(\RF)\times\RH_2^{\prime}(\RF))\rightarrow \CS(\RX_{\lambda}^{\prime}(\RF)): \Phi\mapsto \left(\CT_{\lambda}([(x,g)])\mapsto \int_{\RH(\RF)}\Phi (x.h, h^{-1}g)\ud h\right)
    \]
    and
    \[
    q_{\lambda}:\CS(\RX_{\lambda}(\RF)\times\RH_2^{\prime}(\RF))\rightarrow \CS(\RX_{\lambda}(\RF)):\Phi\mapsto \left(x\mapsto \int_{\RH_2^{\prime}(\RF)}\Phi(x,g)\ud g\right).
    \]
    According to \cite[Section 2.6]{Fol95} and \cite[Theorem B.2.4]{AG09}, both $p_{\lambda}$ and $q_{\lambda}$ are surjective. Suppose $x\in\RX_{\lambda}(\RF)\cap\RX^{\rss}(\RF)$, then note that $\RH_x=(\RH_2^{\prime})_{(\CC_{\lambda}^{\prime}\circ\CC_{\lambda}^{-1})(x)}$, then we have
    \begin{align*}
        \CO_{(\CC_{\lambda}^{\prime}\circ\CC_{\lambda}^{-1})(x)}^{\RH_2^{\prime}}(p_{\lambda}(\Phi))&=\int_{(\RH_2^{\prime})_{(\CC_{\lambda}^{\prime}\circ\CC_{\lambda}^{-1})(x)}(\RF)\backslash\RH_2^{\prime}(\RF)}\int_{\RH(\RF)}\Phi(x.h,h^{-1}g)\ud h\ud g\\
        &=\int_{(\RH_2^{\prime})_{(\CC_{\lambda}^{\prime}\circ\CC_{\lambda}^{-1})(x)}(\RF)\backslash\RH_2^{\prime}(\RF)}\int_{ \RH_x(\RF)\backslash  \RH(\RF)}\int_{\RH_x(\RF)}\Phi (x.kh,h^{-1}k^{-1}g)\ud k\ud h\ud g\\
        &=\int_{\RH_x(\RF)\backslash\RH(\RF)}\int_{\RH_2^{\prime}(\RF)}\Phi(x.h,h^{-1}g)\ud g\ud h =\CO_{x}^{\RH}(q_{\lambda}(\Phi)).
    \end{align*}

    Choose $\lambda_1,\cdots,\lambda_{n+1}$ such that $\displaystyle{\frac{\delta-\lambda_j}{\overline{\delta}-\lambda_j}}$ are distinct, then 
    \[
    \CA=\bigcup_{j=1}^{n+1}\CA_{\lambda_j}
    \]
 as each $Q\in\CA$ is of degree $n$. Then for any $f\in\CS(\RX(\RF))$, write $\displaystyle{f=\sum_{j=1}^{n+1}f_j}$ with $f_j\in\CS(\RX_{\lambda_j}(\RF))$. Lift $f_j$ to some $\Phi_j\in\CS(\RX_{\lambda_j}(\RF)\times\RH_2^{\prime}(\RF))$ and let $f_j^{\prime}:=(p_{\lambda_j})(\Phi_j)$ and $\displaystyle{f^{\prime}=\sum_{j=1}^{n+1}f_j^{\prime}}$. Then for $x^{\prime}\in\RX^{\prime}(\RF)$ such that $Q_{x^{\prime}}=Q_x$,
 \[
 \CO_x^{\RH}(f)=\sum_{\{j\mid  Q_x\in\CA_{\lambda_j}  \}}\CO_x^{\RH}(f_j)=\sum_{\{j\mid Q_{x^{\prime}}\in\CA_{\lambda_j}\}}\CO_{x^{\prime}}^{\RH_2^{\prime}}(f_j^{\prime})=\CO_{x^{\prime}}^{\RH_2^{\prime}}(f^{\prime}).
 \]
Thus we obtain a function $\Delta^{-1}f^\prime$ matching $f$, and the converse is proved similarly.
\end{proof}

\section{Fundamental Lemma}\label{sec_fl}

\subsection{Fundamental Lemma for Unit Elements}

In this section, let $\RF$ be a non-Archimedean local field, and let $\RE=\RF[\delta]$ be a quadratic \'etale $\RF$-algebra which is either split or unramified, with $\delta\in\Fo_{\RE}^{\times}$ if $\RE$ is a field. We assume that $\widetilde\eta$ is unramified.

Write $\Fo_{\RF}$ (resp. $\Fo_{\RE}$) for the ring of integers of $\RF$ (resp. $\RE$), $\Fp_{\RF}$ (resp. $\Fp_{\RE}$) for maximal ideal, $\kappa_{\RF}$ (resp. $\kappa_{\RE}$) for the residue field,
and $q=\#\kappa_{\RF}$. Let $\BL_{\RX}$ and $\BL_{\RX^{\prime}}$ be the characteristic functions of $\RX(\Fo_{\RF})$ and $\RX^{\prime}(\Fo_{\RF})$ respectively, where
\[
\RX(\Fo_{\RF})=\{ x\in\GL_{2n}(\Fo_{\RE})\mid x\overline{x}=1,\; {^t(\RJ x)=-\RJ x}       \}
\]
and
\[
\RX^{\prime}(\Fo_{\RF})=\{x^{\prime}\in\GL_{2n}(\Fo_{\RE})\mid   {^tx^{\prime}=-x^{\prime}}  \}.
\]

\begin{thm}\label{thm_fl}
    Suppose $q>n$. Then the basic functions $\BL_{\RX}$ and $\BL_{\RX^{\prime}}$ match. 
\end{thm}

\begin{proof}
    First consider the split case that $\RE=\RF\times\RF$. In this case,
    \[
    \RX(\RF)=\{  (s,s^{-1})\mid s\in\Fq^{\times}(\RF)  \}
    \]
    and $\RX^{\prime}(\RF)$ consists of pairs of nondegenerate skew-symmetric matrices. If $x=(s,s^{-1})\in\RX^{\rss}(\RF)$, then $x^{\prime}=(\RJ s,\RJ)\in\RX^{\prime}(\RF)$ has the same image in $\CA$ as $x$.

    For $x^{\prime}=(\RJ s,\RJ)\in\RX^{\prime}(\RF)$, we have
    \begin{align*}
    \CO_{x^{\prime}}^{\RH_2^{\prime},\eta}(\BL_{\RX^{\prime}})&=\int_{(\RH_2^{\prime})_{x^{\prime}}(\RF)\backslash\RH_2^{ \prime  }(\RF)}f_0(   {^t g}\RJ sg  )f_0({^tg}\RJ g)\ud g\\
    &=\int_{\RH(\RF)\backslash\RH_2^{\prime}(\RF)}f_0({^tg \RJ g}) \int_{\RH_s(\RF)\backslash\RH(\RF)}f_0({^tg\RJ h^{-1}s h g})\ud h\ud g,
    \end{align*}
    where $f_0$ is the characteristic function of $\Fo_{\RF}$-points of the space of nondegenerate skew-symmetric matrices. Note that $f_0({^tg}\RJ g)=1$ if and only if $g\in\RH(\RF)\RH_2^{\prime}(\Fo_{\RF})$. In the case that $g\in\RH_2^{\prime}(\Fo_{\RF})$, we have
    \[
    f_0({^tg\RJ h^{-1}s h g})=f_0(\RJ h^{-1}sh) = \BL_{\RX}(h^{-1} s h),
    \]
    \begin{align*}
         \CO_{x^{\prime}}^{\RH_2^{\prime},\eta}(\BL_{\RX^{\prime}})&=\int_{\RH(\RF)\backslash\RH(\RF)\RH_2^{\prime}(\Fo_{\RF})}\ud g\int_{\RH_s(\RF)\backslash\RH(\RF)}\BL_{\RX}(h^{-1} s h)\ud h\\
       &  =\frac{\int_{\RH_2^{\prime}(\Fo_{\RF})}\ud g}{   \int_{\RH(\Fo_{\RF})}\ud g  } \CO_{(s,s^{-1})}^{\RH}(\BL_{\RX})= \CO_{(s,s^{-1})}^{\RH}(\BL_{\RX}).
    \end{align*}

Now let us assume $\RE/\RF$ is an unramified field extension. Assume $Q\in\CA(\RF)$. It is easy to see that if $\pi^{-1}(Q)\cap\RX(\Fo_{\RF}) \neq \emptyset$, then $Q\in\Fo_{\RE}[\RT]$ with $Q(0)\in\Fo_{\RE}^{\times}$, which is also a necessary condition for $(\pi^{\prime})^{-1}(Q)\cap\RX^{\prime}(\Fo_{\RF})\neq\emptyset$. If this condition fails, then both orbital integrals for the basic functions are zero, so let us focus on the case that $Q\in\CA^{\rss}(\RF)$ and $Q\in\Fo_{\RE}[\RT]$ with $Q(0)\in\Fo_{\RE}^{\times}$.

As $\{ \zeta \in\kappa_{\RE}^{\times}\mid \zeta^{q+1}=1 \}$ has $q+1>n+1$ elements, there is some $1\neq \zeta\in\kappa_{\RE}$ such that 
$\zeta^{q+1}=1$ and $Q_{\rm red}(\zeta)\neq 0$, where $Q_{\rm red}$ is the image of $Q$ in $\kappa_{\RE}[\RT]$. 
Choose $b\in\Fo_{\RE}^{\times}$ such that
\[
\zeta = \frac{b}{b^q} \mod \Fp_{\RE}.
\]
Let $\displaystyle{z:=\frac{b}{\overline{b}}}$. Then we have 
\[
z\overline{z}=1,\;z-1\in\Fo_{\RE}^{\times}\;\mathrm{and}\;Q(z)\in\Fo_{\RE}^{\times}.
\]
Let $\displaystyle{\lambda:=\frac{z\overline{\delta}-\delta}{z-1} \in\RF}$ and $\alpha=\delta-\lambda$. Then $\displaystyle{z=\frac{\alpha}{\overline{\alpha}}}$. Let $x\in\RX^{\rss}(\RF)$ be such that $Q_x=Q$, then $x\in\RX_{\lambda}(\RF)$. Take
\[
x^{\prime}:=(\CC_{\lambda}^{\prime}\circ\CC_{\lambda}^{-1})(x)=(z-1)\RJ (z-x)^{-1}x.
\]
We claim that $\BL_{\RX^{\prime}}(x^{\prime}.h)=\BL_{\RX}(x.h)$ for any $h\in\RH(\RF)$. Indeed, one can compute directly that
\[
x^{\prime}.h=(z-1)\RJ(z-h^{-1}xh)^{-1} h^{-1}xh.
\]
If $h^{-1}xh\in\RX(\Fo_{\RF})$, then $Q(z)^2$ is a unit, hence $x^{\prime}.h\in\RX^{\prime}(\Fo_{\RF})$. Conversely, if $x^{\prime}.h\in\RX^{\prime}(\Fo_{\RF})$, then 
\[
h^{-1}xh=\overline{x^{\prime}.h}^{-1}(x^{\prime}.h)\in\RX(\Fo_{\RF}).
\]

We next show that $x^{\prime}.g\in\RX^{\prime}(\Fo_{\RF})$ implies $g\in\RH(\RF)\RH_2^{\prime}(\Fo_{\RF})$. Actually, as $\displaystyle{\frac{z\overline{x^{\prime}}-x^{\prime} }{z-1}}=\RJ$,
\[
\frac{z \overline{    {^tg}x^{\prime}g  } -{^tg}x^{\prime}g  }{z-1}={^tg}\RJ g.
\]
Since $z-1\in\Fo_{\RE}^{\times}$, ${^tg\RJ g }$ is an integral skew-symmetric matrix over $\RF$. Noting that
\[
\det ({^t g}\RJ g)=\frac{\det(\overline{    {^tg}x^{\prime}g  } ) }{(z-1)^{2n}}\det (z-g^{-1}xg)=\frac{\det(\overline{    {^tg}x^{\prime}g  } )Q(z)^2}{(z-1)^{2n}}\in\Fo_{\RF}^{\times},
\]
there is some $k\in\RH_2^{\prime}(\Fo_{\RF})$ such that ${^tk}{^tg}\RJ gk=\RJ$, hence $gk\in\RH(\RF)$. Now just as in the split case, we have
\begin{align*}
    \CO_{x^{\prime}}^{\RH_2^{\prime},\eta}(\BL_{\RX^{\prime}})&=\int_{\RH(\RF)\backslash\RH_2^{\prime}(\RF)}\int_{\RH_x(\RF)\backslash\RH(\RF)}\BL_{\RX^{\prime}}(x^{\prime}.(hg)) \eta(\det g)\ud h \ud g\\
    &=\int_{\RH(\RF)\backslash\RH(\RF)\RH_2^{\prime}(\Fo_{\RF})}\int_{\RH_x(\RF)\backslash\RH(\RF)}\BL_{\RX^{\prime}}(x^{\prime}.h)\ud h\ud g\\
    &=\int_{\RH(\RF)\backslash\RH(\RF)\RH_2^{\prime}(\Fo_{\RF})}\ud g \int_{\RH_x(\RF)\backslash\RH(\RF)}\BL_{\RX}(x.h)\ud h=\CO_x^{\RH}(\BL_{\RX}).
\end{align*}
\end{proof}

\subsection{Fundamental Lemma for the Full Hecke Algebra}
Throughout this subsection, we further assume that $q$ is odd if $\RE$ is a field.
Let \[\RB\RC:\CH(\RG^{\prime}(\RF),\RG^{\prime}(\Fo_{\RF}))\rightarrow\CH(\RG(\RF),\RG(\Fo_{\RF}))\] be the spherical Hecke algebra homomorphism corresponding to the unramified base change as in \cite[Proposition 3.4]{Les23}. See also \cite{Min11}. Let $\eta_{\CH}$ be the automorphism 
\[
\CH(\RG^{\prime}(\RF),\RG^{\prime}(\Fo_{\RF}))\rightarrow\CH(\RG^{\prime}(\RF),\RG^{\prime}(\Fo_{\RF})):h\mapsto (g\mapsto \widetilde{\eta}(\det g) h(g)  )
\]
as in \cite{LRZ24}. Write $\widetilde{\RB\RC}=\RB\RC\circ\eta_{\CH}$ for the twisted base change Hecke algebra homomorphism.

\begin{thm}\label{thm_flhk}
    For any $h\in\CH(\RG^{\prime}(\RF),\RG^{\prime}(\Fo_{\RF}))$, the functions $\BL_{\RX^{\prime}}\star h$ and $\BL_{\RX}\star \widetilde{{\RB\RC}}(h)$ match.  
\end{thm}

We begin with some easy lemmas.

\begin{lem}
    For any $h\in\CH(\RG(\RF),\RG(\Fo_{\RF}))$ and $h^{\prime}\in \CH(\RG^{\prime}(\RF),\RG^{\prime}(\Fo_{\RF}))$, we have
    \[
    \BL_{\RX}\star h (x)=\int_{\RH(\RF)}h(g^{-1} g_x)\ud g, \;\mathrm{and}\;  \BL_{\RX^{\prime}}\star h' (x')=\int_{\RH_1^{\prime}(\RF)}h^{\prime}(g^{-1} g_{x^{\prime}})\ud g,
    \]
   where $g_x\in\RG(\RF)$ is a representative of $x\in\RX(\RF)=\RH(\RF)\backslash\RG(\RF)$ and $g_{x^{\prime}}\in\RG^{\prime}(\RF)$ is a representative of $x^{\prime}\in\RX^{\prime}(\RF)=\RH_1^{\prime}(\RF)\backslash\RG^{\prime}(\RF)$.
\end{lem}

\begin{proof}
    It suffices to prove the assertion for the identity elements in the Hecke algebras, which is true because $\RX(\Fo_{\RF})$ (resp. $\RX^{\prime}(\Fo_{\RF})$) is the image of $\RG(\Fo_{\RF})$ (resp. $\RG^{\prime}(\Fo_{\RF})$), and the compatibility of our choices of measures.
\end{proof}

In the following two lemmas, assume that $\RE$ is a field.

\begin{lem}\label{lem_chvar}
    For any $h\in\CH(\GL_n(\RE),\GL_n(\Fo_{\RE}))$ and $x\in\GL_n(\RE)$,
    \begin{align*}
        \int_{\GL_n(\RF)} h(g^{-1} x)|\det g^{-1}x|_{\RE}^{-1}\frac{\ud g}{|\det g|_{\RF}}=\int_{\GL_n(\RF)}h^{\vee}(g^{-1}x)\frac{\ud g}{|\det g|_{\RF}},
    \end{align*}
    where $h^{\vee}(x):=h(x^{-1})$.
\end{lem}

\begin{proof}
 According to \cite[Proposition 3.1]{Off04}, there is some $y\in\GL_n(\RF)$ and $k\in\GL_n(\Fo_{\RE})$ such that 
 \[
 {^t\overline{x}^{-1}}=y x k.
 \]
 Then we have
 \begin{align*}
     \int_{\GL_n(\RF)}h^{\vee}(g^{-1}x)\frac{\ud g}{|\det g|_{\RF}}&=\int_{\GL_n(\RF)}h({^tgyxk})\frac{\ud g}{|\det g|_{\RF}}\\
     &=|\det y|_{\RF}\int_{\GL_n(\RF)}h(g^{-1} x)|\det g|_{\RF}\ud g\\
     &=\int_{\GL_n(\RF)} h(g^{-1}x)|\det (g^{-1}x)|_{\RE}^{-1}\frac{\ud g}{|\det g|_{\RF}}. 
 \end{align*}
\end{proof}

\begin{lem}\label{lem_bcconst}
Let $\RP=\RN\RM$ be the Siegel parabolic subgroup of $\RG$ and $\RP^{\prime}=\RN^{\prime}\RM^{\prime}$ be the maximal parabolic subgroup of $\RG^{\prime}$ corresponding to the partition $(n,n)$. Denote by $\mathscr{C}_{\RP}$ and $\mathscr{C}_{\RP^{\prime}}$ the normalized constant terms. Then for any $h\in\CH(\RG^{\prime}(\RF),\RG^{\prime}(\Fo_{\RF}))$,
\begin{align*}
    \mathscr{C}_{\RP}(\RB\RC(h))(x)=\int_{\GL_n(\RE)}\mathscr{C}_{\RP^{\prime}}(h)(g,gx^{-1})\ud g,\quad x\in\RM(\RF)=\GL_n(\RE).
\end{align*}
\end{lem}

\begin{proof}
    This is due to \cite[Corollary 3.3.2]{Hai09} because here $\RM(\RE)=\GL_n(\RE)\times\GL_n(\RE)$.
\end{proof}

\begin{proof}[Proof of Theorem~\ref{thm_flhk}]
Since $\Delta$ is identically $1$ on $\RX'(\mathfrak o_\RF)$, we have 
\[
\Delta\cdot \bigl(\BL_{\RX^\prime}\star h\bigr)
=\BL_{\RX^\prime}\star\eta_{\mathcal H}(h).
\]
Hence it suffices to prove the untwisted identity 
     \[
      \CO_{x^{\prime}}^{\RH_2^{\prime}}(\BL_{\RX^{\prime}}\star h)=\CO^{\RH}_x(\BL_{\RX}\star\RB\RC(h)).
    \]
    
    Let us first consider the case that $\RE/\RF$ is split. As in the proof of Proposition~\ref{prp_git}, take $x=(s,s^{-1})$ and $x^{\prime}=(\RJ s,\RJ)$ with $s\in\Fq^{\times}(\RF)$. Let $h=h_1\otimes h_2\in\CH(\RG^{\prime}(\RF),\RG^{\prime}(\Fo_{\RF}))=\CH(\GL_{2n}(\RF),\GL_{2n}(\Fo_{\RF}))\otimes \CH(\GL_{2n}(\RF),\GL_{2n}(\Fo_{\RF}))$. Then we have
    \begin{align*}
        \CO_{x^{\prime}}^{\RH_2^{\prime},\eta}(\BL_{\RX^{\prime}}\star h)=\int_{\RH_s(\RF)\backslash\RH_2^{\prime}(\RF)}\BL_{\RX^{\prime}}\star h(x^{\prime}.g^\prime)\ud g^\prime.
    \end{align*}
    
   Let $g_s\in\RH_2^{\prime}(\RF)$ be such that $\RJ s=\RJ.g_s$. Note that then for any element $g^\prime\in\RH_2^{\prime}(\RF)$,
    \begin{align*}
         \BL_{\RX^{\prime}}\star h(x^{\prime}.g^{\prime})&=\int_{\RH_1^{\prime}(\RF)}(h_1\otimes h_2)( g_1^{-1}(g_sg^\prime, g^\prime))\ud g_1\\
         &=\int_{\RH(\RF)\times\RH(\RF)}h_1(g_1^{-1}g_s g^\prime)h_2(g_2^{-1}g^\prime)\ud g_1\ud g_2.
    \end{align*}
    Consequently, 
    \begin{align*}
        \CO_{x^{\prime}}^{\RH_2^{\prime},\eta}(\BL_{\RX^{\prime}}\star h)&=\int_{\RH_s(\RF)\backslash\RH_2^{\prime}(\RF)} \int_{\RH(\RF)\times\RH(\RF)}h_1(g_1^{-1}g_s g^\prime)h_2(g_2^{-1}g^\prime)\ud g_1\ud g_2\ud g^\prime\\
        &=\int_{\RH(\RF)\backslash\RH_2^{\prime}(\RF)}\int_{\RH_s(\RF)\backslash\RH(\RF)}\int_{\RH(\RF)\times\RH(\RF)}h_1(g_1^{-1}g_s g g^{\prime} )h_2(g_2^{-1}g g^\prime)\ud g_1\ud g_2\ud g\ud g^\prime\\
        &=\int_{\RH(\RF)\backslash\RH_2^{\prime}(\RF)} \left(\int_{\RH_{s}(\RF)\backslash \RH(\RF)} \int_{\RH(\RF)}h_1(g_1^{-1} g_s gg^\prime)\ud g_1\ud g\right)\left(   \int_{\RH(\RF)} h_2(g_2^{-1} g^\prime) \ud g_2  \right)\ud g^\prime \\
        &=\int_{\RH_2^{\prime}(\RF)} \left(\int_{\RH_{s}(\RF)\backslash \RH(\RF)} \int_{\RH(\RF)}h_1(g_1^{-1} g_s gg^{\prime })\ud g_1\ud g \right) h_2(g^{\prime })\ud g^{\prime }\\
        &=\int_{\RH_s(\RF)\backslash\RH(\RF)}\int_{\RH(\RF)} h_1\star h_2^{\vee}(g_1^{-1}g_s g )\ud g_1\ud g,
    \end{align*}
    where $h_2^{\vee}(g):=h_2(g^{-1})$. Noting that in the split case $\RB\RC(h_1\otimes h_2)=h_1\star h_2^{\vee}$, we obtain
    \[
      \CO_{x^{\prime}}^{\RH_2^{\prime},\eta}(\BL_{\RX^{\prime}}\star h)=\CO_x^{\RH}(\BL_{\RX}\star \RB\RC(h)).
    \]

    Now assume $\RE/\RF$ is an unramified field extension. Let $Q\in\CA^{\rss}(\RF)$ and $\RL$ be the $\Gal(\RE/\RF)$-fixed subalgebra of $\RE[\RT,\RT^{-1}]/(Q(\RT))$ as in Proposition~\ref{prp_rss}. Fix $\lambda\in\RF$ such that for $\alpha=\delta-\lambda$ we have $\displaystyle{Q \left( \frac{\alpha}{\overline{\alpha}} \right)\neq 0}$. Following Lemma~\ref{lem_chartcomparison}, let $s\in\Fq^{\lambda}(\RF)$ be such that
    \[
    x=\CC_{\lambda}(s)\;\mathrm{and}\;x^{\prime}=\CC_{\lambda}^{\prime}(s).
    \]
   Moreover, as $\RV$ is a free module of rank $2$ over $\RF[s]\cong\RL$, by choosing a polarization $\RV=\RL\oplus\RL$ over $\RL$, we may write $s=s_1\oplus s_2$, and then choose
   \[
   g_x=\begin{pmatrix}
       1+\alpha s_1 & \\ & (1+\overline{\alpha}s_2)^{-1}
   \end{pmatrix}\;\mathrm{and}\; g_{x^{\prime}}=\begin{pmatrix}
       1+\alpha s_1 & \\ & 1
   \end{pmatrix}.
   \]

   Under the above basis, for $v_0=\begin{pmatrix}
       e_\RL\\0
   \end{pmatrix}\in\RL\oplus\RL=\RV$ where $e_\RL\in \RL$ is the identity element, the stabilizer of $v_0$ in $\RH_s(\RF)=\SL_2(\RL)$ is
   \[
   \RN_{s}:=\left\{ \begin{pmatrix}
       1 & \ell \\ & 1
   \end{pmatrix} \mid \ell\in\RL \right\},
   \]
and the $\RH_s$-orbit of $v_0$ is dense in $\RV$. Then we have
\begin{align*}
    \CO_{x^{\prime}}^{\RH_2^{\prime}}(\BL_{\RX^{\prime}}\star h)&=\int_{\RH_1^{\prime}(\RF) \times \RH_s(\RF)\backslash  \RH_2^{\prime}(\RF)} h(g_1^{-1} g_{x^{\prime}}g_2)\ud g_1\ud g_2\\
    &=\int_{\RH_1^{\prime}(\RF)}\int_{\RN_s\backslash\RH_2^{\prime}(\RF)}h(g_1^{-1}g_{x^{\prime}} g_2)1_{\Fo_{\RF}^{2n}}(g_2^{-1}v_0)|\det g_2|_{\RF}^{-1}\ud g_1\ud g_2,
\end{align*}
where we identify $\RV=\RF^{2n}$ by choosing an $\RF$-basis of $\RL$, and the Haar measure $\ud\ell$ on $\RN_s(\RF)$ is normalized such that
\[
\int_{\RN_s\backslash\RH_s(\RF)}1_{\Fo_{\RF}^{2n}}(g^{-1}v_0)\ud g=1.
\]
Similarly, we have
\[
\CO_x^{\RH}(\BL_{\RX}\star \RB\RC(h))=\int_{\RH(\RF)}\int_{\RN_s\backslash\RH(\RF)}\RB\RC(h)(g_1^{-1} g_x g_2)1_{\Fo_{\RF}^{2n}}(g_2^{-1} v_0)|\det g_2|_{\RF}^{-1}\ud g_1\ud g_2.
\]

 We claim that
\begin{align*}
     \CO_{x^{\prime}}^{\RH_2^{\prime}}(\BL_{\RX^{\prime}}\star h)&=c_{\lambda}(s)|\det(1+\alpha s_1)|^{\frac{n}{2}}_{\RE}\int_{\GL_n(\RF)^2}  \int_{\GL_n(\RE)}  \mathscr{C}_{\RP^{\prime}}(h)( g^{-1}g_1^{-1}(1+\alpha s_1) g_2 ,g)|\det g|_{\RE}^{-1}\ud g\\
     &\cdot 1_{\Fo_{\RF}^{n}}(g_2^{-1}e_\RL)|\det(g_1g_2) |^{-1}_\RF\ud g_1\ud g_2
\end{align*}
and
\begin{align*}
&\CO_x^{\RH}(\BL_{\RX}\star \RB\RC(h))\\
&=c_{\lambda}(s)|\det (1+\alpha s_1) |_{\RE}^{\frac{n}{2}}\int_{\GL_n(\RF)^2}\mathscr{C}_{\RP}(\RB\RC(h))(g_1^{-1} (1+\alpha s_1) g_2  ) 1_{\Fo_{\RF}^{n}}(g_2^{-1}e_\RL)|\det(g_1g_2) |^{-1}_\RF\ud g_1\ud g_2,
\end{align*}
where $c_{\lambda}(s)$ is some constant.

In fact, write the Iwasawa decompositions $g_1=n_1m_1k_1$ and $g_2=n_2m_2k_2$ with respect to the Siegel parabolic $\RP_1^{\prime}=\RN_1^{\prime}\RM_1^{\prime}$ of $\RH_1^{\prime}=\Sp_{2n,\RE}$ and the parabolic subgroup $\RP_2^{\prime}=\RN_2^{\prime}\RM_2^{\prime}$ of $\RH_2^{\prime}=\GL_{2n,\RF}$ associated to the partition $(n,n)$. We have
\begin{align*}
    \CO_{x^{\prime}}^{\RH_2^{\prime}}(\BL_{\RX^{\prime}}\star h)&=\int_{\RN_1^{\prime}(\RF)\RM_1^{\prime}(\RF)\RH_1^{\prime}(\Fo_{\RF})}\int_{\RN_s\backslash\RN_2^{\prime}(\RF )\RM_2^{\prime}(\RF)\RH_2^{\prime}(\Fo_{\RF})} h(k_1^{-1}m_1^{-1}n_1^{-1} g_{x^{\prime}} n_2m_2k_2)1_{\Fo_{\RF}^{2n}}(m_2^{-1} v_0)\\
   & \cdot |\det m_2|_{\RF}^{-1} \delta^{-1}_1(m_1)\delta_2^{-1}(m_2)\ud n_1\ud m_1\ud k_1\ud n_2\ud m_2\ud k_2 \\
   &=\int_{\RM_1^{\prime}(\RF)\times\RM_2^{\prime}(\RF)}1_{\Fo_{\RF}^{2n}}(m_2^{-1} v_0)|\det m_2|_{\RF}^{-1} \delta^{-1}_1(m_1)\delta_2^{-1}(m_2)\\
   &\cdot \int_{\RN_1^{\prime}(\RF)\times \RN_s\backslash\RN_2^{\prime}(\RF)}h(m_1^{-1}n_1^{-1} g_{x^{\prime}} n_2m_2)\ud n_1\ud n_2\ud m_1\ud m_2.
\end{align*}
Note that
\[
\RN_1^{\prime}(\RF)=\left\{  \begin{pmatrix}
    \RI_n & n_1^{\prime}\\ & \RI_n
\end{pmatrix} \mid n_1^{\prime} \;\mathrm{is}\;  \mathrm{a}\;  \mathrm{symmetric}\;\mathrm{matrix}\;\mathrm{over}\;\RE  \right\},\;\RN_2^{\prime}(\RF)=\left\{  \begin{pmatrix}
    \RI_n & n_2^{\prime} \\ & \RI_n
\end{pmatrix}  \mid n_2^{\prime}\in\Mat_n(\RF)   \right\}
\]
and
\[
\RN^{\prime}(\RF)=\left\{  \begin{pmatrix}
    \RI_n & n_2^{\prime} \\ & \RI_n
\end{pmatrix}  \mid n_2^{\prime}\in\Mat_n(\RE)   \right\}.
\]
The identity
\[
\begin{pmatrix}
    \RI_n & n_1^{\prime}\\ & \RI_n
\end{pmatrix}^{-1} g_{x^{\prime}}  \begin{pmatrix}
    \RI_n & n_2^{\prime} \\ & \RI_n \end{pmatrix} g_{x^{\prime}}^{-1}=\begin{pmatrix}
        \RI_n & (\RI_n+\alpha s_1)n_2^{\prime}-n_1^{\prime} \\ & \RI_n
    \end{pmatrix}
\]
induces an isomorphism
\[
\RN_s(\RF)\backslash\RN_1^{\prime}(\RF)\times\RN_2^{\prime}(\RF)\rightarrow\RN^{\prime}(\RF):\left(\begin{pmatrix}
    \RI_n & n_1^{\prime}\\ & \RI_n
\end{pmatrix},\begin{pmatrix}
    \RI_n & n_2^{\prime} \\ & \RI_n \end{pmatrix}\right)\mapsto \begin{pmatrix}
        \RI_n & (\RI_n+\alpha s_1)n_2^{\prime}-n_1^{\prime} \\ & \RI_n
    \end{pmatrix}.
\]
Therefore,
\begin{align*}
      \int_{\RN_1^{\prime}(\RF)\times \RN_s\backslash\RN_2^{\prime}(\RF)}h(m_1^{-1}n_1^{-1} g_{x^{\prime}} n_2m_2)\ud n_1\ud n_2=c_{\lambda}(s)\int_{\RN^{\prime}(\RF)}h(m_1^{-1}  n^{\prime} g_{x^{\prime}}m_2)\ud n^{\prime},
\end{align*}
which gives
\begin{align*}
     \CO_{x^{\prime}}^{\RH_2^{\prime}}(\BL_{\RX^{\prime}}\star h)&=c_{\lambda}(s)|\det(1+\alpha s_1)|^{\frac{n}{2}}_{\RE}\int_{\GL_n(\RF)^2}  \int_{\GL_n(\RE)}  \mathscr{C}_{\RP^{\prime}}(h)( g^{-1}g_1^{-1}(1+\alpha s_1) g_2 ,g)|\det g|_{\RE}^{-1}\ud g\\
     &\cdot 1_{\Fo_{\RF}^{n}}(g_2^{-1}e_\RL)|\det(g_1g_2) |^{-1}_\RF\ud g_1\ud g_2.
\end{align*}
The same argument gives $\CO_x^{\RH}(\BL_{\RX}\star \RB\RC(h))$. But in this case, we take the Iwasawa decomposition with respect to the Siegel parabolic $\RP_{\RH}$ of $\RH$, where we have
\[
\RN_{\RH}=\left\{ \begin{pmatrix}
    \RI_n & n\\ & \RI_n
\end{pmatrix}\mid n \;\mathrm{is}\;\mathrm{a}\;\mathrm{symmetric}\;\mathrm{matrix}\;\mathrm{over}\;\RF   \right\},\;\mathrm{and}\;\RN=\left\{  \begin{pmatrix}
    \RI_n & n \\ & \RI_n
\end{pmatrix}      \mid   n\;\mathrm{is}\;\mathrm{Hermitian} \right\},
\]
and the isomorphism is given by
\[
\RN_{\RH}(\RF)\times\RN_s\backslash\RN_{\RH}(\RF)\rightarrow\RN(\RF):\left( \begin{pmatrix}
    \RI_n & n_1\\ & \RI_n
\end{pmatrix},\begin{pmatrix}
    \RI_n & n_2\\ & \RI_n
\end{pmatrix}\right)\mapsto \begin{pmatrix}
    \RI_n &      (\RI_n+\alpha s_1 )n_2(\RI_n+\overline{\alpha}s_2)-n_1  \\ & \RI_n
\end{pmatrix}.
\]
It is a tedious, but routine calculation that the Jacobian is the same as $c_{\lambda}(s)$.

Now according to Lemma~\ref{lem_chvar}, 
\begin{align*}
    &\int_{\GL_n(\RF)}  \int_{\GL_n(\RE)}  \mathscr{C}_{\RP^{\prime}}(h)( g^{-1}g_1^{-1}(1+\alpha s_1) g_2 ,g)|\det g|_{\RE}^{-1}\ud g \frac{\ud g_1}{|\det g_1|_{\RF}}\\
    &=\int_{\GL_n(\RE)}\int_{\GL_n(\RF)}\mathscr{C}_{\RP^{\prime}}(h)(g,g_1^{-1}(1+\alpha s_1)g_2 g^{-1})|\det (g_1^{-1}yg^{-1})|_{\RE}^{-1}\frac{\ud g_1}{|\det g_1|_{\RF}}\ud g\\
    &=\int_{\GL_n(\RE)}\int_{\GL_n(\RF)}\mathscr{C}_{\RP^{\prime}}(h)(g,g(g_1^{-1}y)^{-1})\frac{\ud g_1}{|\det g_1|_{ \RF    }}\ud g,
\end{align*}
where $y := (1+\alpha s_1)g_2$. According to Lemma~\ref{lem_bcconst}, we have
\begin{align*}
    \int_{\GL_n(\RE)}\mathscr{C}_{\RP^{\prime}}(h)(g,g(g_1^{-1}y)^{-1})\ud g=\mathscr{C}_{\RP}(\RB\RC(h))(g_1^{-1}y),
\end{align*}
which implies that 
\begin{align*}
      \CO_{x^{\prime}}^{\RH_2^{\prime}}(\BL_{\RX^{\prime}}\star h)=\CO_x^{\RH}(\BL_{\RX}\star \RB\RC(h)).
\end{align*}
\end{proof}

\section{The Full Global Geometric Comparison}\label{sec_comparison}

In this section, let $\RE/\RF$ be a quadratic field extension of number fields. Let $(\BG,\BH_1,\BH_2,\chi)$ be as in Section~\ref{sec_rtfc} and $\BX=\BH_1\backslash\BG$. Let $\CA:=\BX\sslash\BH_2$, and for any $Q\in\CA(\RF)$, let $\BX_Q:=\pi^{-1}(Q)\subset\BX(\RF)$ be the fiber of $Q$ inside $\BX(\RF)$, where $\pi:\BX\rightarrow\CA$ is the canonical quotient map.

\begin{lem}\label{lem_abs}
    For any $f\in\CS(\Fq(\BA_{\RF}))$, the integral
    \[
    \int_{[\RH]}\sum_{\gamma\in\Fq(\RF)}f( h^{-1}\gamma h)\ud h
    \]
    converges absolutely.
\end{lem}

\begin{proof}
    This is a consequence of \cite[Lemma 5 in no.12 of Chapter 1]{Wei65}.
\end{proof}

\begin{dfn}
   \begin{enumerate}
       \item  For any $g\in\Mat_n(\BA_{\RF})$, define
    \[
    \mathrm{ht}(g):= \prod_\nu \hht_\nu(g):=\prod_{\nu}\max\{1,\max_{i,j}|(g_{ij})_\nu|_{\nu}\}.
    \]
    \item For $g\in\GL_n(\BA_{\RF})$, define
    \[
    \|g\|:=\max(\hht(g),\hht(g^{-1})).
    \]
   \end{enumerate}
   
\end{dfn}

\begin{lem}
    There is some $C>0$ such that
    \[
    \int_{[\RH]}\#\{s\in\Fq(\RF)\mid \hht (s.h)\leq R\}\ud h\ll R^C
    \]
    for any $R\gg 0$.
\end{lem}

\begin{proof}
    Choose a non-negative function $f=\otimes_{\nu}^{\prime}f_{\nu}\in\CS(\Fq(\BA_{\RF}))$ such that
    \begin{enumerate}
        \item when $\nu$ is finite, $f_{\nu}=1_{\Fq(\Fo_{\nu})}$;
        \item when $\nu$ is infinite, $f_{\nu}(s)=1$ when $\hht_\nu(s)=1$.
    \end{enumerate}
    For any $R\geq 1$, let $\Fq_{R}:=\{s\in\Fq(\BA_{\RF})\mid \hht (s)\leq R\}$. According to \cite[Proposition A.1.1]{Beu21}, there is some $C>0$ such that 
    \[
    \vol(\Fq_R)\leq R^C\int_{\Fq(\BA_{\RF})}\hht(s)^{-C}\ud s\ll R^C.
    \]
    Choose a compact neighborhood $\CU$ of $0$ in $\Fq(\BA_{\RF})$ such that $\CU-\CU\subset\Fq_1$, and normalize the Haar measure such that $\vol(\CU)=1$. Then $\Fq_R+\CU\subset\Fq_{cR}$ for some constant $c>0$ that depends only on the field $\RF$. We claim that for any $x\in\Fq(\BA_{\RF})$ and $h\in\RH(\BA_{\RF})$,
    \[
    \sum_{s\in\Fq(\RF)}1_{\CU}(x-s.h)\leq \sum_{s\in\Fq(\RF)}f(s.h).
    \]
    Indeed, if the left-hand side is nonzero, we can choose $s_0\in\Fq(\RF)$ such that $x-s_0.h\in\CU$. Then for every $s\in \Fq(\RF)$ such that $x-s.h\in\CU$,
    \[
    (s-s_0).h=(x-s_0.h)-(x-s.h)\in\CU-\CU\subset\Fq_1.
    \]
    Consequently,
    \[
     \sum_{s\in\Fq(\RF)}1_{\CU}(x-s.h)\leq \sum_{s\in\Fq(\RF)}f((s-s_0).h)=\sum_{s\in\Fq(\RF)}f(s.h).
    \]
    It follows that
    \begin{align*}
        &\#\{s\in\Fq(\RF)\mid \hht (s.h)\leq R\}\\
        &=\sum_{s\in\Fq(\RF),s.h\in\Fq_R}\int_{\Fq_{cR}}1_{\CU}(x-s.h)\ud x\\
        &\leq \int_{\Fq_{cR}}\sum_{s\in\Fq(\RF)}1_{\CU}(x-s.h)\ud x\\
        &\leq \vol(\Fq_{cR})\sum_{s\in\Fq(\RF)}f(s.h)\ll R^C\sum_{s\in\Fq(\RF)}f(s.h).
    \end{align*}
    Integrating over $[\RH]$ and applying Lemma~\ref{lem_abs}, we have
    \[
     \int_{[\RH]}\#\{s\in\Fq(\RF)\mid \hht (s.h)\leq R\}\ud h\ll R^C.
    \]
    \end{proof}

\begin{prp}\label{prop_conv}
    Let $f\in\CS(\BX(\BA_{\RF}))$ ,
    \[
    \int_{[\BH_2]}\sum_{\gamma\in\BX(\RF)}f(\gamma.g)\ud g
    \]
 is absolutely convergent.
   
\end{prp}

\begin{rmk}
    Then for each $Q\in\CA(\RF)$, let us denote
    \[
    \CO^{\BH_2,\chi}_Q(f):= \int_{[\BH_2]}\sum_{\gamma\in\BX_Q}f(\gamma.h)\chi(h)\ud h.
    \]
    Then it is absolutely convergent, as well as
    \[
    \sum_{Q\in\CA({\RF})}\CO_Q^{\BH_2,\chi}(f).
    \]
\end{rmk}

\begin{proof}[Proof of Proposition~\ref{prop_conv}]
    Choose $\lambda_1,\lambda_2,\ldots,\lambda_{n+1}\in\RF$ such that the ratios $\alpha_i/\overline{\alpha_i}$ are pairwise distinct, where $\alpha_i:=\delta-\lambda_i$. Then we have $\bigcup_{i=1}^{n+1} \BX_{\lambda_i}(\RF)=\BX(\RF)$.

    Write
    \[
    \rho_{\lambda}:\Fq^{\lambda}\times\BH_2\rightarrow\BX_{\lambda}:(s,g)\mapsto \left\{ \begin{array}{rcl}
\CC_{\lambda}(s).g & \mbox{for}
&\BX=\RX\\ \CC_{\lambda}^{\prime}(s).g & \mbox{for} & \BX=\RX^{\prime} 
\end{array}\right..
    \]
    Then $\rho_{\lambda}$ admits Zariski-local sections given by $x\mapsto (\CC_{\lambda}^{-1}(x),1)$ for $\BX=\RX$, and $x^{\prime}\mapsto (\RJ^{-1}\cdot {^tg^{-1}}\cdot \tau \cdot g^{-1},g  )$ for $\BX=\RX'$, where recall that we write $x^{\prime}=\sigma+\delta\tau $ and $g$ is such that ${^tg}\RJ g=\sigma+\lambda\tau$.

    For any $x\in\BX_{\lambda}(\BA_{\RF})$ such that $\pi(x)\in\CA(\RF)$ and $\| x\|\leq R$, according to \cite[Proposition A.1.1]{Beu21}, there is some $(s_0,g_0)$ such that $\rho_{\lambda}(s_0,g_0)=x$ and $\max\{  \hht(s_0),\|g_0\|  \}\leq R^C$ for some constant $C$ that is independent of $R$ and $x$.

    For any $R\geq 1$, write
    \[
    \BH_{2,R}:=\{g\in\BH_2(\BA_{\RF})\mid \|g\|\leq R\}\;\mathrm{and}\;\BX_{R}:=\{x\in\BX(\BA_{\RF})\mid \|x\|\leq R\}.
    \] 
Fix a compact neighborhood $\Omega$ of $1$ in $\RH(\BA_{\RF})$. We claim that for $c,C\gg 0$,
\[
\vol(\Omega)1_{\BX_R}(\rho_{\lambda}(s,\xi g))\leq \int_{\RH(\BA_{\RF})}1_{\Fq_{cR^C}}(s.h)1_{\BH_{2,cR^C}}(h^{-1}\xi g)\ud h
\]
for any $s\in\Fq^{\lambda}({\RF})$, $\xi\in\BH_2(\RF)$ and $g\in\BH_2(\BA_{\RF})$. Actually, write $(s_0,g_0)=(s.h_0,h_0^{-1}\xi g)$ for some $h_0\in\RH(\BA_{\RF})$. Then for any $k\in\Omega$, we have 
\[
(s.h_0k,k^{-1}h_0^{-1}\xi g)=(s_0.k,k^{-1}g_0)\in\Fq_{cR^C}\times \BH_{2,cR^C}.
\]
For each $\gamma\in\BX_{\lambda}(\RF)$, choose $(s_{\gamma},h_{\gamma})\in\Fq^\lambda(\RF)\times\BH_2(\RF)$ such that $\rho_{\lambda}(s_{\gamma},h_{\gamma})=\gamma$. Then we have
\begin{align*}
    &\vol(\Omega)\#\{\gamma\in\BX_{\lambda}(\RF)\mid \|\gamma.g\|\leq R \}\\
    &\leq \sum_{\gamma\in\BX_{\lambda}(\RF)}\int_{\RH(\BA_{\RF})}1_{\Fq_{cR^C}}(s_{\gamma}.h)1_{\BH_{2,cR^C}}(h^{-1}h_{\gamma}g)\ud h\\
    &=\int_{[\RH]}\left(  \sum_{s\in\Fq^{\lambda}(\RF)} 1_{\Fq_{cR^C}}(s.h)   \right) \left(   \sum_{\xi \in\BH_2(\RF)} 1_{\BH_{2,cR^C}}(h^{-1}\xi g)  \right)\ud h.
\end{align*}
According to \cite[Proposition A.1.1]{Beu21}, we have $\vol(\BH_{2,cR^C})\ll R^{C^{\prime}}$ for some constant $C^{\prime}$. Consequently,
\begin{align*}
    &\int_{[\BH_2]}\#\{\gamma\in\BX_{\lambda}(\RF)\mid \|\gamma.g\|\leq R \}\ud g\\
    &\ll R^{C^{\prime}}\int_{[\RH]}\#\{s\in\Fq(\RF)\mid \hht (s.h)\leq cR^C \}\ud h \ll R^{C^{''}} 
\end{align*}
for some constant $C^{''}$. Since $f\in\CS(\BX(\BA_{\RF}))$, for every $N>0$, $|f(x)|\ll \|x\|^{-N}$, hence
\begin{align*}
    &\int_{[\BH_2]}\sum_{\gamma\in\BX(\RF)}|f(\gamma.g)|\ud g\\
    &\ll \sum_{j=0}^{\infty}2^{-jN}\int_{[\BH_2]}\#\{\gamma\in\BX(\RF)\mid \|\gamma.g\|\leq 2^{j+1}\}\ud g\\
    &\ll \sum_{j=0}^{\infty}2^{j(C^{''}-N)}<\infty
\end{align*}
as long as we choose $N$ to be large enough.
\end{proof}

\begin{cor}\label{cor_conv}
    For any $f\in\CS(\BG(\BA_{\RF}))$, let 
    \[
    K_f(x,y):=\sum_{\gamma\in\BG(\RF)}f(x^{-1}\gamma y)
    \]
    be the kernel function. Then
    \[
    \int_{[\BH_1]\times[\BH_2]}K_f(x,y)\chi(y)\ud x\ud y
    \]
    is absolutely convergent.
\end{cor}

\begin{proof}
    As
     \[
    \int_{[\BH_1]\times[\BH_2]}\left| K_f(x,y)\chi(y)\right|\ud x\ud y\leq \int_{[\BH_1]\times[\BH_2]}\sum_{\gamma\in\BG(\RF)}|f(x^{-1}\gamma y)|\ud x\ud y,
    \]
    by choosing a non-negative Schwartz function majorizing $|f|$, we may assume $f\geq 0$. Let 
    \[
    f_1(g):=\int_{\BH_1(\BA_{\RF})}f(x^{-1}g)\ud x,
    \]
    then $f_1\in\CS(\BX(\BA_{\RF}))$ and $f_1\geq 0$. Then we have
    \begin{align*}
        \int_{[\BH_1]\times[\BH_2] }K_f(x,y)\ud x\ud y&=\int_{[\BH_2]}\sum_{\gamma\in\BX(\RF)}f_1(\gamma .y)\ud y\\
        &=\sum_{Q\in\CA(\RF)}\int_{[\BH_2]}\sum_{\gamma\in \BX_Q}f_1(\gamma .y)\ud y,
    \end{align*}
    which is absolutely convergent according to Proposition~\ref{prop_conv}.
\end{proof}

The goal of this section is to prove the following theorem of the full geometric comparison.
\begin{thm}\label{thm_geo}
  Let $f=\otimes_{\nu}f_{\nu}\in\CS(\RG(\BA_{\RF}))$ and $f^{\prime}=\otimes_\nu f_\nu'\in\CS(\RG^{\prime}(\BA_{\RF}))$. Write
  \[
  f_{1,\nu}(g):=\int_{\RH(\RF_{\nu})}f_{\nu}(x^{-1}g)\ud x\in\CS(\RX(\RF_{\nu}))\;\mathrm{and}\; f_{1,\nu}^{\prime}(g^{\prime}):=\int_{\RH_1^{\prime}(\RF_{\nu})}f^{\prime}_{\nu}(x^{-1}g^\prime)\ud x\in\CS(\RX^{\prime}(\RF_{\nu}))
  \]
  at every place $\nu $ of $\RF$. Then $f_{1,\nu}=1_{\RX(\Fo_{\nu})}$ and $f_{1,\nu}^{\prime}=1_{\RX^{\prime}(\Fo_{\nu})}$ at almost all places $\nu$. Assume $f_{1,\nu}$ matches $f^{\prime}_{1,\nu}$ at every place $\nu$ of $\RF$. Then
  \[
  \int_{[\RH]\times[\RH]}K_f(x,y)\ud x\ud y=\int_{[\RH_1^{\prime}]\times[\RH_2^{\prime}]}K_{f^{\prime}}(x,y)\eta(\det y)\ud x\ud y.
  \]
\end{thm}

According to the above unfolding process, this is reduced to proving the following theorem.

\begin{thm}\label{thm_full}
    Let $f=\otimes_{\nu}^{\prime}f_{\nu}\in\CS(\RX(\BA_{\RF}))$ and $f^{\prime}=\otimes_{\nu}f_{\nu}^{\prime}\in\CS(\RX^{\prime}(\BA_{\RF}))$. Assume $f_{\nu}$ matches $f_{\nu}^{\prime}$ for every place $\nu$ of $\RF$. Then for any $Q\in\CA(\RF)$, 
    \[
    \CO_Q^{\RH}(f)=\CO_Q^{\RH_2^{\prime},\eta}(f^{\prime}).
    \]
    In particular,
    \[
    \sum_{Q\in\CA(\RF)} \CO_Q^{\RH}(f)=\sum_{Q\in\CA(\RF)}\CO_Q^{\RH_2^{\prime},\eta}(f^{\prime}).
    \]
\end{thm}

To prove Theorem~\ref{thm_full}, we need the following vanishing result, which will be proved at the end of Section~\ref{sec_sing}.

\begin{prp}\label{prp_vanishing}
    Let $\lambda\in\RF$ and $\nu$ be a place of $\RF$. Suppose $f_{\nu}\in\CS(\RX(\RF_{\nu}))$ such that
    \[
    \CO_x^{\RH}(f_{\nu})=0
    \]
    for any regular semisimple element of $\RX_{\lambda}$ over $\RF_{\nu}$. Then for any $f^{\nu}\in\CS(\RX(\BA_{\RF}^{\nu}))$ and $Q\in\CA_{\lambda}(\RF)$,
    \[
    \CO_Q^{\RH}(f_{\nu}\otimes f^{\nu})=0,
    \]
    where $\displaystyle{\BA_{\RF}^{\nu}:=\prod\nolimits^{\prime}_{\nu^{\prime}\neq \nu}}\RF_{\nu^{\prime}}$.
\end{prp}

\begin{proof}[Proof of Theorem~\ref{thm_full}]
    Fix $Q\in\CA(\RF)$ and choose $\lambda\in\RF$ such that $X_Q\subset \RX_{\lambda}(\RF)$ and $\RX^{\prime}_Q\subset\RX_{\lambda}^{\prime}$.

    Let $S$ be a finite set of places of $\RF$ containing all Archimedean places such that for all $\nu\notin S$, the following hold:
    \begin{itemize}
        \item both $f_{\nu}$ and $f_{\nu}^{\prime}$ are basic functions;
        \item $\RX_\lambda$ has a good integral model;
        \item $Q(\alpha/\overline{\alpha})\in \frak o_{\RE_\nu}^\times$, where $\alpha=\delta-\lambda$ and $\RE_\nu:=\RE\otimes_\RF\RF_\nu$.
    \end{itemize}
    For each $\nu\in S$, choose $\rho_{\nu}\in\CC_c^{\infty}(\CA_{\lambda}(\RF_{\nu}))$ that is $1$ in a sufficiently small neighborhood of $Q$. Let 
    \[
    f_{\nu,\rho}:=(\rho_{\nu}\circ\pi)f_{\nu}\;\mathrm{and}\;f_{\nu,\rho}^{\prime}:=(\rho_{\nu}\circ\pi^{\prime})f_{\nu}^{\prime},
    \]
    where $\pi:\RX\rightarrow\CA$ and $\pi^{\prime}:\RX^{\prime}\rightarrow\CA$. Then it is clear that $f_{\nu,\rho}$ matches $f_{\nu,\rho}^{\prime}$. According to the proof of Theorem~\ref{thm_smmatch}, choose $\Phi_{\nu}\in\CS(\RX_{\lambda}(\RF_{\nu})\times\RH_2^{\prime}(\RF_{\nu}))$ such that
    \[
    p_{\lambda,\nu}(\Phi_{\nu})=\Delta_{\nu}f_{\nu,\rho}^{\prime}.
    \]
    Then for every regular semisimple $x\in\RX_{\lambda}(\RF_{\nu})$, and $x^{\prime}=\CC_{\lambda}^{\prime}\circ\CC_{\lambda}^{-1}(x)$, we have
    \begin{align*}
        \CO_x^{\RH}(q_{\lambda,\nu}(\Phi_{\nu}))=\CO_{x^{\prime}}^{\RH_2^{\prime}}(\Delta_{\nu}f_{\nu,\rho}^{\prime})=\CO_x^{\RH}(f_{\nu,\rho}).
    \end{align*}
    Let $\displaystyle{\widetilde{f}:=\otimes_{\nu\in S} q_{\lambda,\nu}(\Phi_{\nu})\otimes \otimes_{\nu\notin S}^{\prime}1_{\RX(\Fo_{\nu})}   }$ and $\Phi:=\otimes_{\nu\in S}\Phi_{\nu}\otimes \otimes_{\nu\notin S}^{\prime}(1_{\RX_{\lambda}(\Fo_{\nu})}\otimes1_{\RH_2^{\prime}}(\Fo_{\nu}))$. Then by a global version of unfolding as in Theorem~\ref{thm_smmatch},
    \begin{align*}
        \CO_Q^{\RH_2^{\prime},\eta}(f^{\prime})&=\int_{\RH(\RF)\backslash \RH_2^{\prime}(\BA)}\sum_{\gamma\in X_Q(\RF)}\int_{\RH(\BA)}\Phi(\gamma.h, h^{-1}g)\ud h\ud g\\
        &=\int_{[\RH]}\sum_{\gamma\in \RX_Q(\RF)}\widetilde{f}(\gamma.h)\ud h=\CO_Q^{\RH}(\widetilde{f}).
    \end{align*}
   Write $S=\{\nu_1,\cdots,\nu_r\}$. Applying Proposition~\ref{prp_vanishing}, we have 
   \begin{align*}
       \CO_Q^{\RH_2^{\prime},\eta}(f^{\prime})&=\CO_Q^{\RH}(\otimes_{\nu\in S}q_{\lambda,\nu}(\Phi_{\nu})\otimes\otimes_{\nu\notin S}^{\prime}f_{\nu}) \\
       &=\CO_Q^{\RH}(f_{\nu_1}\otimes_{ \nu \in S\setminus\{\nu_1\}}  q_{\lambda,\nu}(\Phi_{\nu}) \otimes\otimes_{\nu\notin S}^{\prime}f_{\nu} )=\cdots =\CO_{Q}^{\RH}(f).
   \end{align*}
\end{proof}

\subsection{Harish-Chandra Semisimple Descent}\label{sec_ssdes}

In this section, let $\RF$ be a local field. Consider the action of $\RH=\Sp_{2n}$ on $\Fq_0:=\{s\in\Fq\mid \tr (s)=0\}$. For any $s\in\Fq_0$, let
\[
Q_s(\RT):=\frac{\Pf(\RJ(\RT-s))}{\Pf(\RJ)},
\]
then according to Proposition~\ref{prp_rss}, $s$ is regular semisimple if and only if $Q_s$ is separable. For every semisimple element $s\in\Fq_0(\RF)$, the tangent space to the orbit $s.\RH$ can be identified with
\[
\RT_s(s.\RH)=[s,\Fh]\subset\Fs\Fl_{2n}.
\]
Because $s$ is semisimple, we have the decomposition 
\[
\Fq_0=[s,\Fh]\oplus\Fq_{0,s},
\]
where $\Fq_{0,s}:=\{s^{\prime}\in\Fq_0\mid [s,s^{\prime}]=0\}$. Then $\Fq_{0,s}$ can be identified with the normal space of the orbit $s.\RH$ inside $\Fq_0$ at $s$. According to \cite[Proposition 3.11]{Zha14}, there is an $\RH_s(\RF)$-invariant open neighborhood $\CV$ of $0$ in $\Fq_{0,s}(\RF)$ such that for any $f\in\CC_c^{\infty}(\Fq_0(\RF))$, there is $f_s\in\CC_c^{\infty}(\Fq_{0,s}(\RF))$ such that
\[
\CO_{s+z}^{\RH}(f)=\CO_z^{\RH_s}(f_s),\qquad z\in \CV.
\]
We can also replace $\CC_c^{\infty}(\Fq_{0,s}(\RF))$ with $\CS(\Fq_{0,s}(\RF))$ when $\RF$ is Archimedean just as in \cite[Proposition 6.7]{XZ25} using \cite[Theorem B.2.4]{AG09}. In particular, it holds for any nilpotent element $z\in\Fq_{0,s}(\RF)$ according to \cite[Lemma 2.3.12]{AG09}.

\begin{prp}\label{prp_ssdescent}
   Suppose that $f\in\CS(\Fq_0(\RF))$ satisfies $\CO_s^{\RH}(f)=0$ for every regular semisimple element $s\in\Fq_0(\RF)$. Then for every semisimple element $s\in\Fq_0(\RF)$,  there is some $f_s\in\CS(\Fq_{0,s}(\RF))$ such that
\begin{enumerate}
    \item For every nilpotent element $z\in\Fq_{0,s}(\RF)$,
\[
\CO^{\RH}_{s+z}(f)=\CO_z^{\RH_s}(f_s).
\]
\item For every regular semisimple element $z\in\Fq_{0,s}(\RF)$,
\[
\CO_z^{\RH_s}(f_s)=0.
\]
\end{enumerate}

\end{prp}

\begin{proof}
    Let $s\in\Fq_0(\RF)$ be semisimple. Over the algebraic closure $\overline{\RF}$, for each eigenvalue $\lambda\in\overline{\RF}$ of $s$, let $\RV_{\lambda}$ be the eigenspace and $z_{\lambda}:=z|_{\RV_{\lambda}}$. Then it is easy to see that
  \[
  Q_{s+z}(\RT)=\prod_{\lambda}Q_{z_{\lambda}}(\RT-\lambda).
  \]
  Shrinking $\CV$ if necessary, assume the polynomials $Q_{z_{\lambda}}(\RT-\lambda)$ are pairwise coprime as $Q_0(\RT-\lambda)=(\RT-\lambda)^{\frac{\dim_{\overline{\RF}} \RV_{\lambda}  }{2}}$. Hence, by Proposition~\ref{prp_rss}, $s+z$ is regular semisimple if  $z$ is regular semisimple. 

  Let $\pi_s:\Fq_{0,s}\rightarrow\Fq_{0,s}\sslash\RH_s$. Choose some $\rho\in\CC_c^{\infty}((\Fq_{0,s}\sslash\RH_s)(\RF))$ such that $\rho=1$ in a neighborhood of $\pi_s(0)$ and $\pi_s^{-1}(\mathrm{supp}\;\rho)\subset\CV$. Then it is easy to see that $(\rho\circ\pi_s)f_s\in\CS(\Fq_{0,s}(\RF))$ satisfies $(1)$ and $(2)$.
\end{proof}
	
\subsection{Singular Orbital Integrals}\label{sec_sing}

Let $\RF$ still be a local field. Fix a nontrivial additive character $\psi:\RF\rightarrow\BC^{\times}$. Define the Fourier transform
\[
\BF_{\psi}{f}(x):=\int_{\Fq_0(\RF)}f(y)\psi(\tr (xy))\ud y.
\]
Let 
\[
\CC_0:=\{f\in\CS(\Fq_{0}(\RF))\mid \CO_s^{\RH}(f)=0,\;\forall s\in\Fq_0^{\rss}(\RF)\}.
\]
\begin{prp}\label{prp_fourier}
    If $f\in\CC_0$, then $\BF_{\psi}{f}\in\CC_0$.
\end{prp}

\begin{proof}
      Let us fix a global field $k$ and a place $\nu$ of $k$ such that $\RF=k_{\nu}$. Fix a nontrivial additive character $\otimes_{\nu}^{\prime}\psi_{\nu}$ of $k\backslash\BA_k$ such that $\psi_{\nu}=\psi$. We first assume $s\in\Fq_{0}^{\rss}(k)$.

    We claim that there is another place $\nu^{\prime}\neq \nu$, and a function $\varphi_{\nu^{\prime}}$ such that
    \begin{align*}
        \mathrm{supp}\;\varphi_{\nu^{\prime}}\subset \Fq_{0}^{\rss}(k_{\nu^{\prime}}),\;\mathrm{supp}\;\BF_{\psi^{-1}_{\nu^{\prime}}}{\varphi_{\nu^{\prime}}}\subset \Fq_0^{\rss}(k_{\nu^{\prime}}),\;\mathrm{and}\;\CO_s^{\RH}(\varphi_{\nu^{\prime}})\neq 0.
    \end{align*}

    Indeed, choose a finite place $\nu^{\prime}$ of odd residue characteristic such that $\Fq_0(\Fo_{{\nu^{\prime}}})$ is self-dual with respect to the trace pairing, $s\in\Fq_0(\Fo_{{\nu^{\prime}}})$, $\disc(Q_s)\in\Fo_{{\nu^{\prime}}}^{\times}$ and the conductor of $\psi_{\nu^{\prime}}$ is $\Fo_{{\nu^{\prime}}}$. Consider
    \[
    \varphi_{\nu^{\prime}}(x):=1_{s+\varpi_{\nu^{\prime}}\Fq_{0}(\Fo_{{\nu^{\prime}}})}(x)\psi_{\nu^{\prime}}(\varpi_{\nu^{\prime}}^{-2}(\tr(s(x-s)))).
    \]
    A direct computation shows that
    \[
    \BF_{\psi^{-1}_{\nu^{\prime}}}\varphi_{\nu^{\prime}}(x)=\vol(\varpi_{\nu^\prime}\Fq_{0}(\Fo_{{\nu^{\prime}}}))\cdot 1_{\varpi^{-2}_{\nu^{\prime}} (s+\varpi_{\nu^{\prime}}\Fq_0(\Fo_{{\nu^{\prime}}}) ) }(x)\cdot \psi_{\nu^{\prime}}(-\tr(sx)).
    \]
    Moreover, for $x\in s.\RH(k_{\nu^{\prime}})\cap s+\varpi_{\nu^{\prime}}\Fq_{0}(\Fo_{{\nu^{\prime}}})$, we have
    \[
  2  \tr(s(x-s))=\tr(x^2)-\tr(s^2)-\tr\left((x-s)^2\right)=-\tr((x-s)^2)\in\varpi_{\nu^{\prime}}^2\Fo_{\nu^{\prime}}.
    \]
    Consequently, $\CO_s^{\RH}(\varphi_{\nu^{\prime}})=\CO_s^{\RH}(1_{s+\varpi_{\nu^{\prime}}\Fq_{0}(\Fo_{k_{\nu^{\prime}}})})>0$.

    Now choose a function $\Phi=\otimes_{\nu}^{\prime}\Phi_{\nu}$ such that
    \[
    \Phi_{\nu}=\BF_{\psi}f,\;\Phi_{\nu^{\prime}}=\varphi_{\nu^{\prime}},
    \]
    and $\Phi_{\nu^{''}}\geq 0$ with $\Phi_{\nu^{''}}(s)>0$ at every other place $\nu^{''}\neq \nu,\nu^{\prime}$. Applying the Poisson summation formula for the absolutely convergent integral below, established in Lemma~\ref{lem_abs}, we have
    \[
    \int_{[\RH]}\sum_{\gamma\in\Fq_0(k)}\Phi(\gamma.h)\ud h=\int_{[\RH]}\sum_{\gamma\in\Fq_0(k)}\left( \otimes_{\nu}  \BF_{\psi_{\nu}^{-1}}\Phi_{\nu}\right)(\gamma.h)\ud h,
    \]
   which is zero according to the above choice of $\Phi$. Fix another place $\nu^{''}\neq \nu,\nu^{\prime}$, replace $\Phi_{\nu^{''}}(x)$ by $\rho_n(Q_x)\Phi_{\nu''}(x)$, where $\{\rho_n\}$ is a sequence of approximations of the delta distribution concentrated at $Q_s$. Then by the dominated convergence theorem, we have
   \begin{align*}
       0&=\int_{[\RH]}\sum_{\gamma\in\Fq_0(k),Q_{\gamma}=Q_s}\Phi(\gamma.h)\ud h
       \\&=\vol([\RH_s])\CO_s^{\RH}(\BF_{\psi}(f))\CO_s^{\RH}(\varphi_{\nu^{\prime}})\int_{\RH_s\left(\BA^{\{\nu,\nu^{\prime}\}}_{k}\right)\backslash\RH\left(\BA^{\{\nu,\nu^{\prime}\}}_{k}\right)}\left(\otimes_{\nu^{''}\neq \nu,\nu^{\prime}}\Phi_{\nu^{''}}\right)(s.h)\ud h.
   \end{align*}
   Therefore $\CO_s^{\RH}(\BF_{\psi}(f))=0$. The general case for $s\in\Fq_0^{\rss}(k_\nu)$ follows from the smoothness of the orbital integral on the regular semisimple locus and the density of $k$ in $k_{\nu}$.
\end{proof}

\begin{prp}\label{prp_singext}
    For any $f\in\CC_0$ and $s\in\Fq_0(\RF)$, we have
    \[
    \CO^{\RH}_s(f)=0.
    \]
\end{prp}

\begin{proof}
  We argue by induction on $n$. The case $n=1$ is trivial because $\Fq_0=0$. Now assume $n\geq 2$. Let $s=s_0+u$ be the Jordan decomposition and first suppose $s_0\neq 0$. Write the minimal polynomial of $s_0$ as
  \[
  \prod_{i=1}^r p_i(\RT),
  \]
  and let $\RV_i= \ker p_i(s_0)$. Then 
  \[
  \RV=\bigoplus_{i=1}^r\RV_i,\;\RF[s_0]=\prod_{i=1}^r\RF[\RT]/(p_i(\RT))\;\mathrm{and}\;\RH_{s_0}=\prod_{i=1}^r\Res_{\RF_i/\RF}\Sp(\RV_i),
  \]
  where $\RF_i:=\RF[\RT]/(p_i(\RT))$. Let $f_{s_0}$ be as in Proposition~\ref{prp_ssdescent}. Let $\Fq_i$ be the affine variety defined over $\RF_i$ consisting of elements of $\End_{\RF_i}(\RV_i)$ fixed by the involution $X\mapsto {\RJ_i}^{-1}\cdot {^tX}\cdot \RJ_i$, then we have
  \[
  \Fq_{s_0}\cong\prod_{i=1}^r\Res_{\RF_i/\RF}\Fq_i.
  \]
  Let $\Fq_{i,0}$ be the trace zero subvariety, and $f_{s_0}^{\prime}$ be the pull-back of $f_{s_0}$ to $\displaystyle{\bigoplus_{i=1}^r\Fq_{i,0}(\RF_i)   \subset \Fq_{0,s_0}(\RF)}$. Write $u=(u_i)_{i}$, and since each $u_i$ is nilpotent, $\displaystyle{u\in \bigoplus_{i=1}^r\Fq_{i,0}(\RF_i) }$. According to Proposition~\ref{prp_ssdescent},
  \begin{align*}
      \CO_s^{\RH}(f)=\CO_u^{\RH_{s_0}}(f_{s_0})=
      \left(\bigotimes^r_{i=1}\CO^{\RH_i}_{u_i}\right)(f_{s_0}').
      %\int_{\prod_{i=1}^r(\RH_{i})_{u_i}(\RF_i)\backslash\RH_i(\RF_i)}f^{\prime}_{s_0}(u_1.h_1,\cdots,u_r.h_r)\ud h_1\cdots \ud h_r.
  \end{align*}
  According to Proposition~\ref{prp_ssdescent}, for any regular semisimple elements $z_i\in\Fq_{i,0}(\RF_i)$ where $1\leq i\leq r$, we have
  \[
   \left(\bigotimes^r_{i=1}\CO^{\RH_i}_{z_i}\right)(f_{s_0}')=0.
  %\int_{\prod_{i=1}^r(\RH_{i})_{z_i}(\RF_i)\backslash\RH_i(\RF_i)}f^{\prime}_{s_0}(z_1.h_1,\cdots,z_r.h_r)\ud h_1\cdots \ud h_r=0.
  \]
  Now fix $z_2,\cdots,z_r$, and put
  \[
  f_1:= \left(\operatorname{id}\otimes\bigotimes^r_{i=2}\CO^{\RH_i}_{z_i}\right)(f_{s_0}')\in \CS(\Fq_{1,0}(\RF_1)).
  %f_1:\Fq_{1,0}(\RF_1)\rightarrow\BC:x\mapsto \int_{\prod_{i=2}^r(\RH_{i})_{z_i}(\RF_i)\backslash\RH_i(\RF_i)}f^{\prime}_{s_0}(x,z_2.h_2,\cdots,z_r.h_r)\ud h_2\cdots \ud h_r.
  \]
  Then we have $\CO_{z_1}^{\RH_1}(f_1)=0$ for every regular semisimple element, hence by induction we have $\CO_{u_1}^{\RH_1}(f_1)=0$. By induction again, we have $\CO_{u_i}^{\RH_i}(f_i)=0$ for each $1\leq i\leq r$, where
  \[
f_i:=
\left(
\bigotimes_{j<i}\mathcal O_{u_j}^{\RH_j}
\otimes\operatorname{id}
\otimes
\bigotimes_{j>i}\mathcal O_{z_j}^{\RH_j}
\right)(f'_{s_0})
\in\CS(\mathfrak q_{i,0}(\RF_i)).
\]
  %\begin{align*}
  %&f_i(x)\\
  %&:=\int_{\prod_{j=1}^{i-1}(\RH_{j})_{u_j}(\RF_j)\backslash\RH_j(\RF_j)\times\prod_{j=i+1}^r(\RH_{j})_{z_j}%(\RF_j)\backslash\RH_j(\RF_j)}f^{\prime}_{s_0}(u_1.h_1,\cdots,u_{i-1}.h_{i-1},x,z_{i+1}.h_{i+1}\cdots,z_r.h_r)\prod_{j\neq i}\ud h_j.
  %\end{align*}
  Then we have $\CO_u^{\RH_{s_0}}(f_{s_0})=0$.

  Now suppose $s_0=0$ and $s=u$ is nilpotent. Let $k$ be a global field such that $k_{\nu}=\RF$. Fix another finite place $\nu^{\prime}$ and also fix $\Phi^{\nu,\nu^{\prime}}\in\CC_c^{\infty}\left(\Fq_0\left(\BA^{\{\nu,\nu^{\prime}\}}_k\right)\right)$. Consider the distribution
  \[
  \BT:\CC_c^{\infty}(  \Fq_{0} (k_{\nu^{\prime}}))\rightarrow\BC:\varphi\mapsto \int_{[\RH]}\sum_{\gamma\in\Fq_0(k)}(f\otimes\varphi\otimes\Phi^{\nu,\nu^{\prime}})(\gamma.h)\ud h.
  \]
  Then according to the above we know the support of $\BT$ is contained in the nilpotent cone $\CN(k_{\nu^{\prime}})$ of $\Fq_0(k_{\nu^{\prime}})$. According to the Poisson summation formula, 
  \[
  \BF_{\psi}(\BT)(\varphi):=\BT(\BF_{\psi^{-1}}(\varphi))=\int_{[\RH]}\sum_{\gamma\in\Fq_0(k)}(\BF_{\psi}(f)\otimes\varphi\otimes( \otimes_{\nu^{''}\neq \nu,\nu^{\prime}}\BF_{\psi_{\nu^{''}}} )(\Phi^{\nu,\nu^{\prime}}))(\gamma.h)\ud h
  \]
  is also supported in $\CN(k_{\nu^{\prime}})$ as $\BF_{\psi}(f)\in\CC_0$ according to Proposition~\ref{prp_fourier}. 

  Suppose that $\BT\neq 0$. According to \cite[Corollary 4.3.5]{Aiz13}, its support contains a distinguished element. In our case, an element $x$ is distinguished if
  \[
  \Fq_{0,x}:=\{y\in\Fq_0(k_{\nu'})\mid [y,x]=0   \}\subset\CN(k_{\nu'}).
  \]
 For each partition $\lambda$ of $n$, let $N_{\lambda}$ be the nilpotent Jordan matrix of type $\lambda$ and 
 \[
 u_{\lambda}:=\begin{pmatrix}
     N_{\lambda} & \\ & {^tN_{\lambda}}.
 \end{pmatrix}
 \]
 Then by the definition of $\BT$, we have
 \begin{align*}
     \BT=\sum_{\lambda\vdash n}\vol([\RH_{u_{\lambda}}])\int_{\RH_{u_{\lambda}}\left( \BA_{k}^{\{\nu,\nu^{\prime}\}} \right)\backslash\RH\left( \BA_{k}^{\{\nu,\nu^{\prime}\}} \right)}  \Phi^{\nu,\nu^{\prime}} (u_{\lambda}.h)\ud h \cdot \CO_{u_{\lambda}}^{\RH}(f)\cdot \CO_{u_{\lambda}}^{\RH},
 \end{align*}
 where $\CO_{u_{\lambda}}^{\RH}$ is the distribution given by the orbital integral. Note that only the orbit through $u_{(n)}$ contains a distinguished element by a direct computation.
 
Let $\CU:=\{x\in\Fq_{0}(k_{\nu^{\prime}})\mid x^{n-1}\neq 0 \}$. Then $\CU\cap \CN(k_{\nu^{\prime}})=u_{(n)}.\RH(k_{\nu^{\prime}})$. Consequently the restriction of $\BT$ to $\CU$ is a nonzero multiple of the orbital integral $\CO^{\RH}_{u_{(n)}}$.

For any $t\in k_{\nu^{\prime}}^{\times}$, consider the scaling map $\rho(t):\Fq_0(k_{\nu^{\prime}})\rightarrow \Fq_0(k_{\nu^{\prime}}):x\mapsto t^{-1}x$, as it is easy to see that the orbital integral $\CO_{u_{(n)}}^{\RH}$ is a homogeneous distribution of degree $\displaystyle{-\frac{3n(n-1)}{2}}$, then the induced map
\[
(\rho(t))(\BT|_{\CU}):=(\varphi\mapsto \BT( x\mapsto \varphi(t^{-1}x)   ))=|t|^{\frac{3n(n-1)}{2}}(\BT|_{\CU}).
\]
But according to \cite[Theorem 5.1.5]{AG09}, we know 
\[
(\rho(t))(\BT|_{\CU})=\delta(t)|t|^{\frac{2n^2-n-1}{2}}\BT|_{\CU}
\]
for some eighth root of unity $\delta(t)\in\mu_8$. Therefore $\BT|_{\CU}=0$, hence $\BT=0$. Now we can choose non-negative $\Phi^{\nu,\nu^{\prime}}$ such that
\[
\Phi^{\nu,\nu^{\prime}}(u_{\lambda})> 0,\;\forall\lambda\vdash n .
\]
Then we have
\[
\CO^{\RH}_{u_{\lambda}}(f)=0,\;\forall\lambda\vdash n,
\]
which finishes the proof.
\end{proof}

Finally, let us finish the proof of Proposition~\ref{prp_vanishing}.
\begin{proof}[Proof of Proposition~\ref{prp_vanishing}]
     Let us first show that $\CO_x^{\RH}(f_{\nu})=0$ for any $x\in\RX_{\lambda}(\RF_{\nu})$.  Let $Q=\pi(x)\in\CA_\lambda(\RF_\nu)$ and choose
$\rho\in C_c^\infty(\CA_\lambda(\RF_\nu))$
which is $1$ in a neighborhood of $Q$.
Define
\[
\varphi=\bigl((\rho\circ\pi)f_\nu\bigr)\circ\CC_\lambda
\]
on  $\Fq^\lambda(\RF_\nu)$ and extend it by zero to $\Fq(\RF_\nu)$, which is denoted by $\varphi\in \CS(\Fq(\RF_\nu))$. As $\Fq(\RF_{\nu})=\RF_{\nu}\oplus\Fq_{0}(\RF_{\nu})$, for $a\in \RF_\nu$ define $\varphi_a\in\CS(\Fq_0(\RF_\nu))$ by
     \[
\varphi_a(s):=\varphi(a\RI_{2n}+s),\;s\in\Fq_0(\RF_{\nu}).
     \]
     For any $s\in\Fq_0^{\rss}(\RF_{\nu})$ and $t:=a\RI_{2n}+s$, if $t\notin\Fq^{\lambda}(\RF_{\nu})$, then $\CO_{s}^{\RH}(\varphi_a)=0$ by construction. If $t\in\Fq^{\lambda}(\RF_{\nu})$, then
     \[
     \CO_{s}^{\RH}(\varphi_a)=\int_{\RH_s(\RF_{\nu})\backslash\RH(\RF_{\nu})}\varphi(a\RI_{2n}+s.h)\ud h=\rho(\pi(\CC_\lambda(t)))\CO_{\CC_{\lambda}(t)}^{\RH}(f_{\nu})=0
     \]
     by assumption as $\CC_{\lambda}(t)$ is regular semisimple. According to Proposition~\ref{prp_singext}, $\CO_s^{\RH}(\varphi_a)=0$ for any $s\in\Fq_0(\RF_{\nu})$, and any $a\in\RF_{\nu}$. Put $a:=\frac{\tr(\CC_{\lambda}^{-1}(x))}{2n}$ and $s:=\CC_{\lambda}^{-1}(x)-a\RI_{2n}$. Then we have
     \[
     \CO_x^{\RH}(f_{\nu})=\CO_s^{\RH}\left(\varphi_a\right)=0.
     \]

     Now for $Q\in\CA_{\lambda}(\RF)$, 
     \begin{align*}
         \CO_Q^{\RH}(f_{\nu}\otimes f^{\nu})&=\int_{[\RH]}\sum_{\gamma\in\RX_Q(\RF)}(f_{\nu}\otimes f^{\nu})(\gamma.h)\ud h\\
         &=\sum_{\gamma\in\RX_Q(\RF)/\RH(\RF)}\vol([\RH_{\gamma}])\CO_{\gamma}^{\RH}(f_{\nu})\int_{\RH_{\gamma}\left(\BA^{\{\nu\}}_{\RF}\right)\backslash\RH_{}\left(\BA^{\{\nu\}}_{\RF}\right)}f^{\nu}(\gamma.h)\ud h=0.
     \end{align*}
\end{proof}

\bibliographystyle{alpha}
	\bibliography{references}

@article {AG08,
    AUTHOR = {Aizenbud, Avraham and Gourevitch, Dmitry},
     TITLE = {Schwartz functions on {N}ash manifolds},
   JOURNAL = {Int. Math. Res. Not. IMRN},
  FJOURNAL = {International Mathematics Research Notices. IMRN},
      YEAR = {2008},
    NUMBER = {5},
     PAGES = {Art. ID rnm 155, 37},
      ISSN = {1073-7928,1687-0247},
   MRCLASS = {46T30 (14P20 46F05)},
  MRNUMBER = {2418286},
MRREVIEWER = {Michael\ Kunzinger},
       DOI = {10.1093/imrn/rnm155},
       URL = {https://doi-org.proxy1.library.jhu.edu/10.1093/imrn/rnm155},
}

@article {AG09,
    AUTHOR = {Aizenbud, Avraham and Gourevitch, Dmitry},
     TITLE = {Generalized {H}arish-{C}handra descent, {G}elfand pairs, and
              an {A}rchimedean analog of {J}acquet-{R}allis's theorem},
      NOTE = {With an appendix by the authors and Eitan Sayag},
   JOURNAL = {Duke Math. J.},
  FJOURNAL = {Duke Mathematical Journal},
    VOLUME = {149},
      YEAR = {2009},
    NUMBER = {3},
     PAGES = {509--567},
      ISSN = {0012-7094,1547-7398},
   MRCLASS = {22E50 (14L24 20G05 22E45)},
  MRNUMBER = {2553879},
MRREVIEWER = {Oksana\ S.\ Yakimova},
       DOI = {10.1215/00127094-2009-044},
       URL = {https://doi-org.proxy1.library.jhu.edu/10.1215/00127094-2009-044},
}

@article {Aiz13,
    AUTHOR = {Aizenbud, Avraham},
     TITLE = {A partial analog of the integrability theorem for
              distributions on {$p$}-adic spaces and applications},
   JOURNAL = {Israel J. Math.},
  FJOURNAL = {Israel Journal of Mathematics},
    VOLUME = {193},
      YEAR = {2013},
    NUMBER = {1},
     PAGES = {233--262},
      ISSN = {0021-2172,1565-8511},
   MRCLASS = {32P05 (22E50 46S10 58A30)},
  MRNUMBER = {3038552},
MRREVIEWER = {Anton\ Deitmar},
       DOI = {10.1007/s11856-012-0088-y},
       URL = {https://doi-org.proxy1.library.jhu.edu/10.1007/s11856-012-0088-y},
}

@article {Beu21,
    AUTHOR = {Beuzart-Plessis, Rapha\"el},
     TITLE = {Comparison of local relative characters and the
              {I}chino-{I}keda conjecture for unitary groups},
   JOURNAL = {J. Inst. Math. Jussieu},
  FJOURNAL = {Journal of the Institute of Mathematics of Jussieu. JIMJ.
              Journal de l'Institut de Math\'ematiques de Jussieu},
    VOLUME = {20},
      YEAR = {2021},
    NUMBER = {6},
     PAGES = {1803--1854},
      ISSN = {1474-7480,1475-3030},
   MRCLASS = {22E50 (11F70 22E55)},
  MRNUMBER = {4332778},
MRREVIEWER = {Baiying\ Liu},
       DOI = {10.1017/S1474748019000707},
       URL = {https://doi-org.proxy1.library.jhu.edu/10.1017/S1474748019000707},
}

@article {BP21,
    AUTHOR = {Beuzart-Plessis, Rapha\"el},
     TITLE = {A new proof of the {J}acquet-{R}allis fundamental lemma},
   JOURNAL = {Duke Math. J.},
  FJOURNAL = {Duke Mathematical Journal},
    VOLUME = {170},
      YEAR = {2021},
    NUMBER = {12},
     PAGES = {2805--2814},
      ISSN = {0012-7094,1547-7398},
   MRCLASS = {22E50 (11F85)},
  MRNUMBER = {4305382},
MRREVIEWER = {Nadya\ Gurevich},
       DOI = {10.1215/00127094-2020-0090},
       URL = {https://doi-org.proxy1.library.jhu.edu/10.1215/00127094-2020-0090},
}

@article {BPCZ22,
    AUTHOR = {Beuzart-Plessis, Rapha\"el and Chaudouard, Pierre-Henri and
              Zydor, Micha{\l}},
     TITLE = {The global {G}an-{G}ross-{P}rasad conjecture for unitary
              groups: the endoscopic case},
   JOURNAL = {Publ. Math. Inst. Hautes \'Etudes Sci.},
  FJOURNAL = {Publications Math\'ematiques. Institut de Hautes \'Etudes
              Scientifiques},
    VOLUME = {135},
      YEAR = {2022},
     PAGES = {183--336},
      ISSN = {0073-8301,1618-1913},
   MRCLASS = {22E50 (11F70 11R39 22E55)},
  MRNUMBER = {4426741},
MRREVIEWER = {Dongwen\ Liu},
       DOI = {10.1007/s10240-021-00129-1},
       URL = {https://doi-org.ezp2.lib.umn.edu/10.1007/s10240-021-00129-1},
}

@article {BPLZZ21,
    AUTHOR = {Beuzart-Plessis, Rapha\"el and Liu, Yifeng and Zhang, Wei and
              Zhu, Xinwen},
     TITLE = {Isolation of cuspidal spectrum, with application to the
              {G}an-{G}ross-{P}rasad conjecture},
   JOURNAL = {Ann. of Math. (2)},
  FJOURNAL = {Annals of Mathematics. Second Series},
    VOLUME = {194},
      YEAR = {2021},
    NUMBER = {2},
     PAGES = {519--584},
      ISSN = {0003-486X,1939-8980},
   MRCLASS = {11F67 (11F70 11F72)},
  MRNUMBER = {4298750},
MRREVIEWER = {Bin\ Xu},
       DOI = {10.4007/annals.2021.194.2.5},
       URL = {https://doi-org.proxy1.library.jhu.edu/10.4007/annals.2021.194.2.5},
}

@article {BPC25,
    AUTHOR = {Beuzart-Plessis, Rapha\"el and Chaudouard, Pierre-Henri},
     TITLE = {The global {G}an-{G}ross-{P}rasad conjecture for unitary
              groups. {II}. {F}rom {E}isenstein series to {B}essel periods},
   JOURNAL = {Forum Math. Pi},
  FJOURNAL = {Forum of Mathematics. Pi},
    VOLUME = {13},
      YEAR = {2025},
     PAGES = {Paper No. e16, 98},
      ISSN = {2050-5086},
   MRCLASS = {22E50 (11F70 11F72 11R39 22E55)},
  MRNUMBER = {4904352},
MRREVIEWER = {Zhengyu\ Mao},
       DOI = {10.1017/fmp.2025.8},
       URL = {https://doi-org.proxy1.library.jhu.edu/10.1017/fmp.2025.8},
}

@misc{BZSV24,
      title={Relative {L}anglands Duality}, 
      author={David Ben-Zvi and Yiannis Sakellaridis and Akshay Venkatesh},
      year={2024},
      eprint={2409.04677},
      archivePrefix={arXiv},
      primaryClass={math.RT},
      url={https://arxiv.org/abs/2409.04677}, 
      note={arXiv2409.04677},
}

@article {DP19,
    AUTHOR = {Dijols, Sarah and Prasad, Dipendra},
     TITLE = {Symplectic models for unitary groups},
   JOURNAL = {Trans. Amer. Math. Soc.},
  FJOURNAL = {Transactions of the American Mathematical Society},
    VOLUME = {372},
      YEAR = {2019},
    NUMBER = {3},
     PAGES = {1833--1866},
      ISSN = {0002-9947,1088-6850},
   MRCLASS = {22E50},
  MRNUMBER = {3976579},
MRREVIEWER = {Jeffrey\ D.\ Adler},
       DOI = {10.1090/tran/7651},
       URL = {https://doi-org.ezp2.lib.umn.edu/10.1090/tran/7651},
}

@book {Fol95,
    AUTHOR = {Folland, Gerald B.},
     TITLE = {A course in abstract harmonic analysis},
    SERIES = {Studies in Advanced Mathematics},
 PUBLISHER = {CRC Press, Boca Raton, FL},
      YEAR = {1995},
     PAGES = {x+276},
      ISBN = {0-8493-8490-7},
   MRCLASS = {43-01 (22-01 46-01)},
  MRNUMBER = {1397028},
MRREVIEWER = {Robert\ S.\ Doran},
}

@article {JR92,
    AUTHOR = {Jacquet, Herv\'e{} and Rallis, Stephen},
     TITLE = {Symplectic periods},
   JOURNAL = {J. Reine Angew. Math.},
  FJOURNAL = {Journal f\"ur die Reine und Angewandte Mathematik. [Crelle's
              Journal]},
    VOLUME = {423},
      YEAR = {1992},
     PAGES = {175--197},
      ISSN = {0075-4102,1435-5345},
   MRCLASS = {22E55 (11F70)},
  MRNUMBER = {1142486},
MRREVIEWER = {Stephen\ Gelbart},
       DOI = {10.1515/crll.1992.423.175},
       URL = {https://doi-org.proxy1.library.jhu.edu/10.1515/crll.1992.423.175},
}

@article {Hai09,
    AUTHOR = {Haines, Thomas J.},
     TITLE = {The base change fundamental lemma for central elements in
              parahoric {H}ecke algebras},
   JOURNAL = {Duke Math. J.},
  FJOURNAL = {Duke Mathematical Journal},
    VOLUME = {149},
      YEAR = {2009},
    NUMBER = {3},
     PAGES = {569--643},
      ISSN = {0012-7094,1547-7398},
   MRCLASS = {22E50 (20G25)},
  MRNUMBER = {2553880},
MRREVIEWER = {Anne-Marie\ H.\ Aubert},
       DOI = {10.1215/00127094-2009-045},
       URL = {https://doi.org/10.1215/00127094-2009-045},
}

@article {JR92b,
    AUTHOR = {Jacquet, Herv\'e{} and Rallis, Stephen},
     TITLE = {Kloosterman integrals for skew symmetric matrices},
   JOURNAL = {Pacific J. Math.},
  FJOURNAL = {Pacific Journal of Mathematics},
    VOLUME = {154},
      YEAR = {1992},
    NUMBER = {2},
     PAGES = {265--283},
      ISSN = {0030-8730,1945-5844},
   MRCLASS = {11F70 (22E50)},
  MRNUMBER = {1159511},
MRREVIEWER = {Stephen\ Gelbart},
       URL = {http://projecteuclid.org.proxy1.library.jhu.edu/euclid.pjm/1102635621},
}

@incollection {JR11,
    AUTHOR = {Jacquet, Herv\'e{} and Rallis, Stephen},
     TITLE = {On the {G}ross-{P}rasad conjecture for unitary groups},
 BOOKTITLE = {On certain {$L$}-functions},
    SERIES = {Clay Math. Proc.},
    VOLUME = {13},
     PAGES = {205--264},
 PUBLISHER = {Amer. Math. Soc., Providence, RI},
      YEAR = {2011},
      ISBN = {978-0-8218-5204-0},
   MRCLASS = {22E55 (11F72)},
  MRNUMBER = {2767518},
MRREVIEWER = {Christian\ A.\ Zorn},
}

@article {Les23,
    AUTHOR = {Leslie, Spencer},
     TITLE = {A fundamental lemma for the {H}ecke algebra: the
              {J}acquet-{R}allis case},
   JOURNAL = {J. Number Theory},
  FJOURNAL = {Journal of Number Theory},
    VOLUME = {243},
      YEAR = {2023},
     PAGES = {475--494},
      ISSN = {0022-314X,1096-1658},
   MRCLASS = {22E50 (11F70 20C08 20G05)},
  MRNUMBER = {4502241},
MRREVIEWER = {Neven\ Grbac},
       DOI = {10.1016/j.jnt.2022.06.003},
       URL = {https://doi-org.proxy1.library.jhu.edu/10.1016/j.jnt.2022.06.003},
}

@article {LO22,
    AUTHOR = {Lapid, Erez and Offen, Omer},
     TITLE = {Explicit {P}lancherel formula for the space of symplectic
              forms},
   JOURNAL = {Int. Math. Res. Not. IMRN},
  FJOURNAL = {International Mathematics Research Notices. IMRN},
      YEAR = {2022},
    NUMBER = {18},
     PAGES = {14255--14294},
      ISSN = {1073-7928,1687-0247},
   MRCLASS = {43A85 (33C80)},
  MRNUMBER = {4485957},
MRREVIEWER = {Raffaela\ Capitanelli},
       DOI = {10.1093/imrn/rnab106},
       URL = {https://doi-org.proxy1.library.jhu.edu/10.1093/imrn/rnab106},
}

@article {LRZ24,
    AUTHOR = {Li, Chao and Rapoport, Michael and Zhang, Wei},
     TITLE = {Arithmetic fundamental lemma for the spherical {H}ecke
              algebra},
   JOURNAL = {Manuscripta Math.},
  FJOURNAL = {Manuscripta Mathematica},
    VOLUME = {175},
      YEAR = {2024},
    NUMBER = {1-2},
     PAGES = {1--51},
      ISSN = {0025-2611,1432-1785},
   MRCLASS = {11G18 (11F70 14C25)},
  MRNUMBER = {4790550},
MRREVIEWER = {Zhengyu\ Mao},
       DOI = {10.1007/s00229-024-01572-0},
       URL = {https://doi-org.proxy1.library.jhu.edu/10.1007/s00229-024-01572-0},
}

@incollection {Min11,
    AUTHOR = {M{\'i}nguez, Alberto},
     TITLE = {Unramified representations of unitary groups},
 BOOKTITLE = {On the stabilization of the trace formula},
    SERIES = {Stab. Trace Formula Shimura Var. Arith. Appl.},
    VOLUME = {1},
     PAGES = {389--410},
 PUBLISHER = {Int. Press, Somerville, MA},
      YEAR = {2011},
      ISBN = {978-1-57146-227-5},
   MRCLASS = {22E50},
  MRNUMBER = {2856377},
}

@article {MO17,
    AUTHOR = {Mitra, Arnab and Offen, Omer},
     TITLE = {Vanishing of local symplectic periods for cuspidal
              representations of the unitary group},
   JOURNAL = {C. R. Math. Acad. Sci. Paris},
  FJOURNAL = {Comptes Rendus Math\'ematique. Acad\'emie des Sciences. Paris},
    VOLUME = {355},
      YEAR = {2017},
    NUMBER = {1},
     PAGES = {15--19},
      ISSN = {1631-073X,1778-3569},
   MRCLASS = {22E50 (11F70)},
  MRNUMBER = {3590280},
MRREVIEWER = {Ivan\ Mati\'c},
       DOI = {10.1016/j.crma.2016.11.009},
       URL = {https://doi-org.proxy1.library.jhu.edu/10.1016/j.crma.2016.11.009},
}

@article {MWZ26,
    AUTHOR = {Mao, Zhengyu and Wan, Chen and Zhang, Lei},
     TITLE = {Relative {L}anglands duality for some strongly tempered
              spherical varieties},
   JOURNAL = {Invent. Math.},
  FJOURNAL = {Inventiones Mathematicae},
    VOLUME = {243},
      YEAR = {2026},
    NUMBER = {3},
     PAGES = {993--1036},
      ISSN = {0020-9910,1432-1297},
   MRCLASS = {11F67 (11F72)},
  MRNUMBER = {5008159},
MRREVIEWER = {Zhaolin\ Li},
       DOI = {10.1007/s00222-025-01388-z},
       URL = {https://doi-org.proxy1.library.jhu.edu/10.1007/s00222-025-01388-z},
}

@article {Off04,
    AUTHOR = {Offen, Omer},
     TITLE = {Relative spherical functions on {$\wp$}-adic symmetric spaces
              (three cases)},
   JOURNAL = {Pacific J. Math.},
  FJOURNAL = {Pacific Journal of Mathematics},
    VOLUME = {215},
      YEAR = {2004},
    NUMBER = {1},
     PAGES = {97--149},
      ISSN = {0030-8730,1945-5844},
   MRCLASS = {11F70 (22E50 43A85 43A90)},
  MRNUMBER = {2060496},
MRREVIEWER = {Solomon\ Friedberg},
       DOI = {10.2140/pjm.2004.215.97},
       URL = {https://doi.org/10.2140/pjm.2004.215.97},
}

@article {Off06,
    AUTHOR = {Offen, Omer},
     TITLE = {On symplectic periods of the discrete spectrum of {${\rm
              GL}_{2n}$}},
   JOURNAL = {Israel J. Math.},
  FJOURNAL = {Israel Journal of Mathematics},
    VOLUME = {154},
      YEAR = {2006},
     PAGES = {253--298},
      ISSN = {0021-2172,1565-8511},
   MRCLASS = {11F70 (11F67 22E55)},
  MRNUMBER = {2254544},
MRREVIEWER = {Solomon\ Friedberg},
       DOI = {10.1007/BF02773610},
       URL = {https://doi-org.proxy1.library.jhu.edu/10.1007/BF02773610},
}

@article {Off06b,
    AUTHOR = {Offen, Omer},
     TITLE = {Residual spectrum of {${\rm GL}_{2n}$} distinguished by the
              symplectic group},
   JOURNAL = {Duke Math. J.},
  FJOURNAL = {Duke Mathematical Journal},
    VOLUME = {134},
      YEAR = {2006},
    NUMBER = {2},
     PAGES = {313--357},
      ISSN = {0012-7094,1547-7398},
   MRCLASS = {11F70 (11F67 22E50)},
  MRNUMBER = {2248833},
MRREVIEWER = {Solomon\ Friedberg},
       DOI = {10.1215/S0012-7094-06-13423-3},
       URL = {https://doi-org.proxy1.library.jhu.edu/10.1215/S0012-7094-06-13423-3},
}

@article {SV17,
    AUTHOR = {Sakellaridis, Yiannis and Venkatesh, Akshay},
     TITLE = {Periods and harmonic analysis on spherical varieties},
   JOURNAL = {Ast\'erisque},
  FJOURNAL = {Ast\'erisque},
    NUMBER = {396},
      YEAR = {2017},
     PAGES = {viii+360},
      ISSN = {0303-1179,2492-5926},
      ISBN = {978-2-85629-871-8},
   MRCLASS = {22E50 (11F67)},
  MRNUMBER = {3764130},
MRREVIEWER = {Arnab\ Mitra},
       DOI = {10.24033/ast.1040},
       URL = {https://doi-org.proxy1.library.jhu.edu/10.24033/ast.1040},
}

@article {Wal85,
    AUTHOR = {Waldspurger, J.-L.},
     TITLE = {Sur les valeurs de certaines fonctions {L} automorphes en leur centre de sym\'etrie},
   JOURNAL = {Compositio Math.},
  FJOURNAL = {Compositio Mathematica},
    VOLUME = {54},
      YEAR = {1985},
    NUMBER = {2},
     PAGES = {173--242},
      ISSN = {0010-437X,1570-5846},
   MRCLASS = {11F70 (22E55)},
  MRNUMBER = {783510},
MRREVIEWER = {Stephen\ Gelbart},
       URL = {http://www.numdam.org/item?id=CM_1985__54_2_121_0},
}

@article {Wei65,
    AUTHOR = {Weil, Andr\'e},
     TITLE = {Sur la formule de {S}iegel dans la th\'eorie des groupes
              classiques},
   JOURNAL = {Acta Math.},
  FJOURNAL = {Acta Mathematica},
    VOLUME = {113},
      YEAR = {1965},
     PAGES = {1--87},
      ISSN = {0001-5962,1871-2509},
   MRCLASS = {14.50 (10.00)},
  MRNUMBER = {223373},
MRREVIEWER = {A.\ Kirillov},
       DOI = {10.1007/BF02391774},
       URL = {https://doi-org.proxy1.library.jhu.edu/10.1007/BF02391774},
}

@misc{WX24,
      title={On the $\mathrm{Sp}_{2n}$-distinguished automorphic spectrum of $\mathrm{U}_{2n}$}, 
      author={Kewen Wang and Yu Xin},
      year={2024},
      note={arXiv2412.05518},
      eprint={2412.05518},
      archivePrefix={arXiv},
      primaryClass={math.NT},
      url={https://arxiv.org/abs/2412.05518}, 
}

@article {XZ25,
    AUTHOR = {Xue, Hang and Zhang, Wei},
     TITLE = {Twisted linear periods and a new relative trace formula},
   JOURNAL = {Peking Math. J.},
  FJOURNAL = {Peking Mathematical Journal},
    VOLUME = {8},
      YEAR = {2025},
    NUMBER = {3},
     PAGES = {533--600},
      ISSN = {2096-6075,2524-7182},
   MRCLASS = {11F70},
  MRNUMBER = {4950603},
MRREVIEWER = {Seewoo\ Lee},
       DOI = {10.1007/s42543-023-00073-5},
       URL = {https://doi-org.proxy1.library.jhu.edu/10.1007/s42543-023-00073-5},
}

@article {Yam14,
    AUTHOR = {Yamana, Shunsuke},
     TITLE = {Symplectic periods of the continuous spectrum of {${\rm
              GL}(2n)$}},
   JOURNAL = {Ann. Inst. Fourier (Grenoble)},
  FJOURNAL = {Universit\'e{} de Grenoble. Annales de l'Institut Fourier},
    VOLUME = {64},
      YEAR = {2014},
    NUMBER = {4},
     PAGES = {1561--1580},
      ISSN = {0373-0956,1777-5310},
   MRCLASS = {11F67 (11F70)},
  MRNUMBER = {3329673},
MRREVIEWER = {Jannis\ A.\ Antoniadis},
       DOI = {10.5802/aif.2890},
       URL = {https://doi-org.proxy1.library.jhu.edu/10.5802/aif.2890},
}

@article {Yun11,
    AUTHOR = {Yun, Zhiwei},
     TITLE = {The fundamental lemma of {J}acquet and {R}allis},
      NOTE = {With an appendix by Julia Gordon},
   JOURNAL = {Duke Math. J.},
  FJOURNAL = {Duke Mathematical Journal},
    VOLUME = {156},
      YEAR = {2011},
    NUMBER = {2},
     PAGES = {167--227},
      ISSN = {0012-7094,1547-7398},
   MRCLASS = {22E35 (17B45)},
  MRNUMBER = {2769216},
MRREVIEWER = {Anne-Marie\ H.\ Aubert},
       DOI = {10.1215/00127094-2010-210},
       URL = {https://doi-org.proxy1.library.jhu.edu/10.1215/00127094-2010-210},
}

@article {Zha14,
    AUTHOR = {Zhang, Wei},
     TITLE = {Fourier transform and the global {G}an-{G}ross-{P}rasad
              conjecture for unitary groups},
   JOURNAL = {Ann. of Math. (2)},
  FJOURNAL = {Annals of Mathematics. Second Series},
    VOLUME = {180},
      YEAR = {2014},
    NUMBER = {3},
     PAGES = {971--1049},
      ISSN = {0003-486X,1939-8980},
   MRCLASS = {11F70 (11F67)},
  MRNUMBER = {3245011},
MRREVIEWER = {Shuichiro\ Takeda},
       DOI = {10.4007/annals.2014.180.3.4},
       URL = {https://doi-org.ezp2.lib.umn.edu/10.4007/annals.2014.180.3.4},
}
\end{document}